\documentclass[11pt,letterpaper]{amsart}
\usepackage[margin=1.2in]{geometry}
\usepackage{amsmath} 
\makeatletter 
\usepackage{amssymb}
\usepackage{tikz-cd}
\usepackage{tikz,float,caption}
\usepackage{xcolor}
\usetikzlibrary{arrows.meta}
\usetikzlibrary{decorations.pathmorphing}
\usetikzlibrary{patterns} 
\usetikzlibrary{arrows.meta,calc,decorations.markings,patterns,cd,patterns.meta}
\usetikzlibrary{decorations.pathreplacing} 

\usepackage[bb=ams,scr=euler]{mathalpha}

\usepackage{bbding} 

\usepackage[colorlinks=true,linkcolor=blue, citecolor=blue]{hyperref}
\usepackage{tikz,float,caption}
\usetikzlibrary{arrows.meta,calc,decorations.markings,patterns,cd,patterns.meta}

\usepackage{enumitem}
\setenumerate{
  label=(\roman*),
}

\usepackage[colorinlistoftodos]{todonotes}

\usepackage{thmtools}
\declaretheoremstyle[headfont=\normalsize\normalfont\bfseries,notefont=\mdseries,
notebraces={(}{)},bodyfont=\normalfont\itshape,postheadspace=0.5em, spaceabove=3mm, spacebelow=2mm]{italstyle}

\declaretheorem[style=italstyle,name=Theorem, numberwithin=section]{theorem}

\declaretheorem[style=italstyle,name=Corollary, sibling=theorem]{corollary}

\declaretheorem[style=italstyle,name=Proposition, sibling=theorem]{prop}
\declaretheorem[style=italstyle,name=Lemma, sibling=theorem]{lemma}

\declaretheorem[style=italstyle,name=Remark, sibling=theorem]{remark}
\declaretheorem[style=italstyle,name=Example, sibling=theorem]{example}
\declaretheorem[style=italstyle,name=Question, sibling=theorem]{question}

\newcommand{\abs}[1]{\left|#1\right|}

\renewcommand{\H}{\mathbb{H}}

\newcommand{\RR}{\mathcal{R}}

\newcommand{\SH}{\mathrm{SH}}
\newcommand{\eps}{\epsilon}

\newcommand{\norm}[1]{\left\lVert#1\right\rVert}

\newcommand{\pr}{\mathrm{pr}}
\newcommand{\R}{\mathbb{R}}
\newcommand{\D}{\mathbb{D}}
\newcommand{\C}{\mathbb{C}}
\newcommand{\F}{\mathbb{F}}

\def\@secnumfont{\bfseries}
\renewcommand\section{\@startsection{section}{1}{0pt}{-3.5ex \@plus -1ex \@minus -.2ex}{2.3ex \@plus.2ex}{\centering\itshape}}

\renewcommand{\subsection}{\@startsection{subsection}{2}%
  \z@{.5\linespacing\@plus.7\linespacing}{-.5em}%
  {\normalfont\itshape}}
\renewcommand{\u}[1]{\underline{#1}}

\newcommand{\Z}{\mathbb{Z}}
\newcommand{\Q}{\mathbb{Q}}
\renewcommand{\t}[1]{\widetilde{#1}}

\newcommand{\m}{\mathrm{m}}

\newcommand{\pss}{\mathrm{PSS}}

\newcommand{\CF}{\mathrm{CF}}
\newcommand{\HF}{\mathrm{HF}}
\newcommand{\QH}{\mathrm{QH}}
\renewcommand{\H}{\mathrm{H}}
\renewcommand{\QH}{\mathrm{QH}}

\newcommand{\K}{\mathbb{K}}

\newcommand{\Flux}{\mathrm{Flux}}
\newcommand{\Sh}{\mathrm{Sh}}
\newcommand{\ev}{\mathrm{ev}}

\title[]{Relative symplectic cohomology and spectral capacity}
\author{Habib Alizadeh and Yash Deshmukh}
\makeatother

\begin{document}
\begin{abstract}
It is well-known that the spectral capacity of a Liouville domain is finite if and only if the symplectic homology of the domain vanishes. Moreover, the symplectic homology capacity bounds the spectral capacity from above. We show that an analogue of this result holds in the closed case: for every compact subset $K$ of any closed symplectic manifold, the spectral capacity of $K$ is finite if and only if the relative symplectic cohomology of $K$ vanishes. Moreover, we bound the (cohomological) spectral capacity of $K$ from below by the negative of the Novikov torsion of its relative symplectic cohomology. Using this we derive a max-type energy-capacity inequality. As an application we prove a version of Polterovich's Poisson bracket conjecture for arbitrary open covers of any closed symplectic manifold with the constant appearing in the inequality governed by a given heavy set, extending previous known results on the conjecture. In addition, we completely characterize symplectic balls with vanishing relative symplectic cohomology in complex projective spaces, and show that every large enough symplectic ball contains a Lagrangian torus with non-zero (twisted) quantum cohomology. 
\end{abstract}
\maketitle

\setcounter{tocdepth}{2} 
\tableofcontents

\section{Introduction}
Let $(W,\omega)$ be a Liouville domain, a compact symplectic manifold with non-empty boundary $\partial W$ so that $\omega = d\alpha$ and for $X$ satisfying $\omega(X, -) = \alpha$ we have $X$ is outward transverse to $\partial W$. The flow $\psi_{X,t}$ of $X$ is called the Liouville flow, it satisfies $\psi_{X,t}^{*}\omega = e^{t}\omega$, and it induces a radial coordinate $r: W\rightarrow \R$ defined by
$$r(x) = e^{t};\ \psi_{X,t}^{-1}(x)\in \partial W.$$
A neighborhood of $\partial W$ is symplectically identified with $(1-\eps,1]_{r}\times \partial W$ equipped with the symplectic form $d(r\alpha|_{\partial W})$ for some small $\eps > 0$ and one can attach $(1-\eps, \infty)\times \partial W$ to $W$ to obtain what is so called the Liouville completion of $W$ denoted by $\widehat{W} = W\sqcup \partial W \times [1,\infty)$ and equipped with the symplectic form $d(r\alpha|_{\partial W})$. Let $H: W\times \R/\Z \rightarrow \R$ be a time-dependent smooth manifold that is compactly supported in the interior of $W$. The Floer cohomology $\HF(H)$ of $H$, defined via a limiting process, is well-known to be isomorphic to $\H^{*}(W)$. Let $1\in \H^{0}(W)$ be the unit class and $c(1,H)$ be the spectral invariant of $1$ relative to $H$ as in \S\ref{sec:spectral_invariants}. We define the spectral capacity of $W$ by
$$c(W):=\inf\{c(1,H) : H\in C_{c}^{\infty}(W\times \R/\Z)\}.$$
Let $\SH(W)$ be the symplectic cohomology \cite{floer-hofer-salamon-transversality-95} of $W$ which is defined as the direct limit of a family of Floer cohomology groups: 
$$\SH(W) := \lim_{\longrightarrow}\HF(H_{k}),$$ 
where $\{H_{k}\}$ is a sequence of Hamiltonians defined on the completion $\widehat{W}$ of the Liouville domain $W$ that are of the form $s_{k}r$ near the boundary $\partial W$ and outside of $W$ for a monotonically increasing sequence of (generic) numbers $s_{k}\to \infty$ as $k\to \infty$, where the morphisms are the Floer continuation maps $\HF(H_{k}) \rightarrow \HF(H_{k+1})$. If $H$ and $K$ are two Hamiltonians linear at infinity with the same slope then $\HF(H)$ and $\HF(K)$ are isomorphic via canonical continuation maps. Define $\SH^{s}(W)$ to be $\HF(H)$ where $H$ is a Hamiltonian linear at infinity with slope $s$ for every $s\in \R$ that is not a Reeb period of $R$; the latter is a vector field on $\partial W$ satisfying $\alpha|_{\partial W}(R) =1$ and $d\alpha(R,-) = 0$. Fix a small $\eps > 0$ and let $c_{\eps, s}: \H^{*}(W)\cong \SH^{\eps}(W)\rightarrow \SH^{s}(W)$ be the continuation map. Define,
$$c_{\SH}(W):= \inf\{s: c_{\eps,s}(1) = 0\};$$
see \cite{Viterbo-99, MR4423620}. This is well-known to define a symplectic capacity for Liouville domains $W$ (in $\C^{n}$); see \cite{MR1306732}. It was shown by Benedetti and Kang \cite{MR4423620} that if $\SH(W) = 0$, i.e., $c_{\SH}(W)<\infty$, then,
$$c(W) \geq -c_{\SH}(W).$$
Later it was shown by Mailhot \cite{MR4840380} that if $c(W)>-\infty$ then $\SH(W) = 0$. Hence, $c(W)$ is finite if and only if $c_{\SH}(W)$ is finite, and if they are finite then $c(W) \geq -c_{\SH}(W)$; we remark that they use $\F_{2}$-coefficients and here we will use the Novikov rings with ground field $\Q$.

Let $(M,\omega)$ be a closed symplectic manifold and $K\subset M$ be any compact subset. There is an analogue of the symplectic cohomology defined for the pair $(M,K)$ by Varolgunes \cite{varolgunes-rel-symp-hom-21} that is called the relative symplectic cohomology of $K$ and is denoted by $\SH_{M}(K,\Lambda^{0}_{\K})$. Here $\K$ is a fixed base field and in this paper is equal to $\Q$, and
$$\Lambda^{0}_{\mathbb{K}} = \{\textstyle{\sum}_{i\geq 0} k_{i}T^{r_{i}} : k_{i}\in \mathbb{K}, r_{i}\in \mathbb{R}_{\geq 0}, \lim_{i\to \infty}r_{i}= +\infty\},$$
is the Novikov ring; see \S\ref{rel_symp_cohom} for a detailed definition. One can analogously associate an invariant to the relative symplectic cohomology which we call the Novikov torsion of $K$:
$$D_{K}:= \inf\{D\geq 0 : T^{D}\SH_{M}(K, \Lambda^{0}_{\K}) = 0\}.$$
This notion was introduced by Varolgunes \cite[Remark 4.2.8]{varolgunes-thesis} and was subsequently studied in \cite{Ahn2025Comparison, disckstein-ganor-26, symplectophagy}. This is a finite number if $\SH_{M}(K,\Lambda_{\K}) = 0$ where $\Lambda_{\K}$ is defined similarly to $\Lambda^{0}_{\K}$ except that the exponents $r_{i}$ can be any real number and not necessarily non-negative; see \S\ref{sec:228}. On the other hand one can define the following spectral capacity of an arbitrary compact subset $K$:
$$c(K):= \sup_{K\subset U}\inf\{c(1,H) : H\in C_{c}^{\infty}(U\times \R/\Z)\},$$
where the supremum is over all open neighborhoods $U$ of $K$ and $1\in \QH^{0}(M,\omega)$ is the unit element. Our main theorem, proved in \S\ref{sec:proofs_mainthm}, is the following analogue of the result of Benedetti-Kang-Mailhot:
\begin{theorem}\phantomsection\label{thm:main_theorem_intro}
Let $(M,\omega)$ be any closed symplectic manifold and $K$ be any compact subset of $M$. Then, $c(K)$ is finite if and only if $D_{K}$ is finite. Moreover, if they are finite then $c(K)\geq -D_{K}$.
\end{theorem}
\begin{remark}\label{rmk:gromov_width}
It was pointed out to us by Dickstein, Ganor, and Zapolsky that as a consequence of Theorem \ref{thm:main_theorem_intro} and a result of Usher \cite[Proposition 4.1]{MR2661273} we get that 
\begin{equation}\label{eq:gromov_width_ineq}
w_{G}(K)\leq D_{K}
\end{equation} 
where $w_{G}(K)$ is the Gromov width of $K$, and this resolves a conjecture of Varolgunes, as stated in \cite[Remark 3.3.5]{varolgunes-thesis}, which was previously proved for $\C P^{n}$ in \cite[\S1.7.6]{disckstein-ganor-26}. The inequality \eqref{eq:gromov_width_ineq} and its application to Varolgunes conjecture was first established in their work \cite{DGF}, where they use the existence of almost units for relative symplectic cohomology, see the discussion in \cite[\S2.3]{MR4808384}; the details of their construction appear in \cite{DGF}. The arguments in this paper instead use properties of raised units explained in \S\ref{sec:unital_alg} (cf.\@  Lemma \ref{lem:torsion_vs_almost_units}).
\end{remark}
We also refer to \cite[Theorem 1.2]{Ahn2025Comparison} for a similar result proved when $(M,\omega)$ is symplectically aspherical and $K$ is an index bounded Liouville domain.

A compact subset $K\subset M$ is called heavy if for every time independent Hamiltonian function $H$ one has $\mu(H)\leq \sup_{K}H$ and it is called super-heavy if for every time independent Hamiltonian function $H$ one has $\mu(H) \geq \inf_{K}H$ where,
$$\mu(H):= \lim_{k\to \infty}\frac{c(1, kH)}{k}.$$
It is known \cite[Theorem 1.7]{mak-sun-umut-24} that a compact set $K$ is heavy if and only if $\SH_{M}(K,\Lambda)\neq 0$, equivalently $D_{K}=\infty$. This implies that if $c(K)$ is finite then $K$ is not heavy and $\SH_{M}(K,\Lambda_{\K}) = 0$ and so $D_{K}$ is finite. The converse however does not easily follow from \cite{mak-sun-umut-24}; see the proof in \S\ref{sec:proofs_mainthm}.
	It was also proved in \cite[Theorem 1.7(C)]{mak-sun-umut-24} that if $K$ is super-heavy then it is SH-full i.e. $\SH_{M}(L;\Lambda)=0 \text{ for every compact subset } L \subset M \setminus K.$ A partial converse was given by Theorem 1.13 in loc.\@ cit. Our main result provides a full converse of this statement, completing the characterization of super-heaviness in terms of relative symplectic cohomology. We thank Yuhan Sun for pointing this out to us.
\begin{corollary}\label{cor:super_heavy_intro}
Let $K$ be a compact subset in a closed symplectic manifold  $(M,\omega)$. Then $M$ is super-heavy if and only if it is SH-full.
\end{corollary}
The proof is provided in Section 3.1, see Corollary \ref{cor:super_heavy}.

Combining our main result with the energy-capacity inequality in \cite[Theorem 1.11]{disckstein-ganor-26} (cf.\@ \cite{varolgunes-rel-symp-hom-21}) we observe that for a stably displaceable $K$,
\[-c(K) \leq D_{K} \leq e_{st}(K) \leq e(K),\]
where $e_{st}(K)$ and $e(K)$ are the stable displacement energy and displacement energy of $K$, respectively. In particular, we have energy-capacity max inequality:
\begin{corollary}\phantomsection\label{cor:disjoint_union}
	Let $U_1,\dots,U_N$ be open subsets of a closed symplectic manifold $(M,\omega)$ such that $\overline U_i$ are pairwise disjoint and displaceable. Let $H \in C^{\infty}(M\times \R/\Z)$ be a Hamiltonian supported inside $\bigcup_i U_i$. Then
	\[ \abs{c(H)} \leq \max_i D_{\bar{U}_i}\leq \max_{i} e(\bar{U}_{i}).\]
\end{corollary}
The main application of Corollary \ref{cor:disjoint_union} is to the following question of Polterovich \cite{MR3183407}: Let $(M,\omega)$ be a closed symplectic manifold. Recall that for any open cover $\mathcal U=\{U_i\}_{i=1}^N$ of $M$, the \emph{Poisson bracket invariant} $pb(\mathcal U)$ of $\mathcal U$ is defined as
\[ pb(\mathcal U) = \inf_{\{f_i\}} \max_{x,y \in [-1,1]^N} \norm{\left\{\sum_i x_i f_i, \sum_i y_i f_i\right\}}_{\infty},\]
where the infimum is taken over all partitions of unity $\{f_i\}$ subordinate to the cover $\mathcal U$. For any open set $U \subset M$, let $e(U)$ denote the displacement energy of $U$.
\begin{question}[{Polterovich \cite[Question 8.1]{MR3183407}}]
	Does there exists a constant $C>0$, depending only on $(M,\omega)$, such that for any cover $\mathcal U$ of $M$ by displaceable open sets,
	\[ pb(\mathcal U) \geq \frac{C}{e(\mathcal U)},\]
\end{question}
The questions was answered in affirmative when $M$ is a surface in \cite{MR4115283} and for surfaces of of genus $g \geq 1$ in \cite{MR4803427}. The higher dimensional case is open in general (see below for some partial results). We have the following result pertaining this question: Let $L \subset M$ be a subset and $m \geq 0$ be an integer. We say that an open cover $\mathcal U$ of $M$ is \emph{$(L,m)$-regular} if for every $x \in L$,
\[ \# \{ i \, \mid \, x \in U_i \} \leq m+1.\]
\begin{corollary}\phantomsection\label{cor:pb_bound}
	Suppose that $L \subset M$ is a heavy subset, and $m \geq 0$ is an integer. Then for any $(L,m)$-regular cover $\mathcal U$ of $M$ by displaceable open sets,
	\begin{equation}\phantomsection\label{eq:pb_ineq}
    pb(\mathcal U) \geq \frac{1}{2m^2(m+1)^2e(\mathcal U)}.
    \end{equation}
\end{corollary}
When $(M,\omega)$ is monotone and $L=M$ our result recovers, with possibly weaker constant, the results of Seyfaddini \cite[Theorem 9]{MR3395260}, Ishikawa \cite[Proposition 5.1]{MR3545016}, Tanny \cite[Corollary 1.10]{MR4583958}, Buhovsky--Tanny \cite[Example 1.9]{MR4844096}. The improvement in our result is three-fold: (i) we do not impose the monotonicity assumption on the ambient manifold, (ii) we do not impose any conditions on open sets in the cover $\mathcal U$, and (iii) we only require our cover to be $(L,m)$-regular with respect to a heavy set $L$, in particular away from $L$ we allow an open set in the open cover to intersect arbitrarily many other elements in the cover. All of these have been part of the hypotheses of the results cited above (see Remark \ref{rem:cor_pb} for a summary of the hypotheses).

The proof of our result, as well as the consequences mentioned here, are based on adapting the strategy carried out in \cite{MR3183407}.

In the light of our main result, a natural question is when does $\SH_{M}(K,\Lambda_{\K})$ vanish? This is partially answered in \cite[Proposition 4.5]{MR3545016}: in the following theorem monotone means $[\omega]= \lambda c_{1}(TM,\omega)$ on the image $\H_{2}^{S}(M,\Z)$ of $\pi_{2}(M)$ under the Hurewicz map,
\begin{theorem}
Let $(M,\omega)$ be a closed symplectic manifold of dimension $2n$ that is either Calabi-Yau, $c_{1}(TM,\omega) = 0$, or monotone with monotonicity constant $\lambda$. Suppose $\bar{B}(r_{*})\subset M$ is any closed symplectic ball with any radius $r_{*}>0$; when $\lambda >0$, assume that $\pi r_{*}^{2}<\lambda n$. Then $c(\bar{B}(r_{*}))= -\pi r_{*}^{2}$. In particular, for such balls one has $\SH_{M}(\bar{B}(r_{*}), \Lambda_{\K}) = 0$.
\end{theorem}
On the complementary cases, i.e., a large ball in a positive monotone symplectic manifold, we prove two results, Theorem \ref{thm:nilp_obst_intro} and Theorem \ref{thm:large_ball_HPM_intro}, providing different algebraic criterion on the ambient manifold which guarantee that every ``large ball'' has non-zero relative symplectic cohomology; see \S\ref{sec:alg_obst}.
\begin{theorem}\phantomsection\label{thm:nilp_obst_intro}
Let $(M,\omega)$ be a closed monotone symplectic manifold with monotonicity constant $\lambda >0$. Assume that $B(r_{*})\subset M$ is a symplectic ball with $\pi r_{*}^{2}\geq \lambda n$. If $\SH_{M}(\bar{B}(r_{*}), \Lambda_{\K}) = 0$ then there must be a quantum class of the form
$$x = \mu + \sum_{r_{i}\neq 0}x_{i}T^{r_{i}}\in \QH^{2n}(M, \Lambda_{\K})$$ 
that is nilpotent, there is an integer $k$ with $x^{k} = 0$, where $x_{i}\in \H^{*}(M,\K)$.
\end{theorem}
As a corollary it follows that for \emph{any} (not necessarily toric which is studied in \cite{disckstein-ganor-26}) closed symplectic ball $\bar{B}(r)\subset \C P^{n}$ one has 
$$\pi r^{2}<\frac{n}{n+1} \iff \SH_{\C P^{n}}(\bar{B}(r), \Lambda_{\K}) = 0;$$
the Fubini-Study form is used on $\C P^{n}$ and is normalized so that the projective line has area $1$. Let $L$ be a (spin) closed Lagrangian submanifold with minimal Maslov number at least $2$ in a closed symplectic manifold $(M,\omega)$. It is well-known, see Theorem \ref{theorem:lagrangian_control}, that if $\QH(L,\Lambda^{\rho})$ does not vanish for some choice of a local system 
$$\rho\in \mathrm{Hom}_{0}(\H_{1}(L,\Z), \C^{*}),$$ 
then the Lagrangian submanifold $L$ is heavy and hence $\SH_{M}(L,\Lambda_{\K})\neq 0$; see \S\ref{sec:twist_LQH} for the definition of $\Lambda^{\rho}$. Suppose that $(M,\omega)$ is \emph{homologically} positive monotone symplectic manifold,
$$[\omega] = \lambda c_{1}(TM,\omega) \text{ on } \H_{2}(M,\Z) \text{ for some } \lambda >0.$$
Let $B(r)\subset M$ be a symplectic ball with $\pi r^{2} > \lambda n$. There is a particular monotone Lagrangian torus inside $B(r)$:
\begin{equation}\phantomsection\label{eq:the_lag_torus_intro}
L = \{\pi\abs{z_{i}}^{2} = \lambda;  1\leq i\leq n\}.
\end{equation}
In \S\ref{sec:gromov_width_lag}, we compute the Landau-Ginzburg potential $W_{L}$ of $L$ using a result of Shelukhin, Tonkonog, and Vianna which studies the Landau-Ginzburg potentials via certain Lagrangian isotopies. For a local system $\rho$ that is a critical point of $W_{L}$ one has $\QH(L,\Lambda^{\rho})\neq 0$. We show,
\begin{theorem}\phantomsection\label{thm:large_ball_HPM_intro}
Suppose $(M,\omega)$ is a closed homologically positive monotone symplectic manifold with monotonicity constant $\lambda>0$, i.e., $[\omega] = \lambda c_{1}$ on $\H_{2}(M,\Z)$. Assume that it has a non-zero quantum period $p_{d}(M)$ for some $d\geq 1$. Then, for every symplectic ball $B(r)$ with $\pi r^{2}>\lambda n$ and the Lagrangian torus $L\subset B(r)$ as in \eqref{eq:the_lag_torus_intro} one has,
$$\QH(L,\Lambda^{\rho})\neq 0,$$
for some choice of local system $\rho$ on $L$. Consequently, $\SH_{M}(\bar{B}, \Lambda_{\K})\neq 0$.
\end{theorem}
As an application we show that $W_{L}$ has a critical point for every such Lagrangian torus $L$ inside any symplectic ball $B(r)\subset \C P^{n}$ with $\pi r^{2} > \lambda n$; this provides an alternative proof for characterization of symplectic balls in $\C P^{n}$ with vanishing relative symplectic cohomology discussed above.

\section*{Acknowledgments}
We are grateful to Egor Shelukhin for posing the question addressed by our main result, Theorem \ref{thm:main_theorem_intro}, and for encouraging us to write this paper. We thank Adi Dickstein, Yaniv Ganor, and Frol Zapolsky for pointing out to us the relation between our Theorem \ref{thm:main_theorem_intro} and an inequality appearing in their work \cite{DGF}; see Remark \ref{rmk:gromov_width}. We are also grateful to them for reading our manuscript and providing valuable suggestions for its improvement. We thank Yuhan Sun for pointing out Corollary \ref{cor:super_heavy_intro} to us. We are also grateful to Umut Varolgunes for helpful comments on our manuscript.

This project was initiated during HA's visit to the Institute for Advanced Study in Spring 2025, where YD was a postdoctoral fellow. We thank the Institute for its stimulating research environment and hospitality. YD also thanks Simons Center for Geometry and Physics for its hospitality and support. HA was partially supported by National Key R\&D Program of China Grant No. 2023YFA1010500 and NSFC Grants No. 12301081. YD was partially supported by the National Science Foundation grant DMS-2424441. 

\section*{AI disclosure}
The first part of the main theorem, Theorem \ref{thm:main_theorem_intro}, was initially proved by the authors under the monotonicity assumption on the ambient symplectic manifold and the compact set being symplectomorphic to certain domains including all symplectic balls. This result was subsequently extended to arbitrary closed symplectic manifolds, along with the quantitative statement in the second part of Theorem \ref{thm:main_theorem_intro}, in conversations with GPT-6.2 Astra. Moreover, the use of quantum periods in \S4 was suggested by Astra. We also acknowledge the use of ChatGPT for detecting and fixing some minor errors in the preliminary version of the paper. The manuscript was written entirely by the authors, who take full responsibility for the correctness of all statements and arguments. 

\section{Relative symplectic cohomology}\phantomsection\label{sec:rel_sym_hom}
\subsection{Hamiltonian Floer cohomology}\phantomsection\label{sec:abs_ham_floer_theory}
Fix $H: M \times S^{1} \rightarrow \R$. Let $LM$ be the space of contractible free loops in $M$ and let $\t{L}M_{\omega,c_{1}}$ be a covering of $LM$ consisting of pairs $(x, \xi)$ where $x: S^{1}\rightarrow M$ is a free loop in $M$ and $\xi: \D \rightarrow M$ is a map that restricts to $x$ on $\partial \D = S^{1}$ where we say $(x,\xi) \sim_{\omega, c_{1}} (y,\eta)$ if and only id $x = y$ and $\omega(\bar{\xi}\# \eta) =c_{1}(\bar{\xi}\# \eta) = 0$ and $\bar{\xi}$ is the capping $\xi$ with reverse orientation and $\bar{\xi} \# \eta$ is their topological concatenation. Define the action functional $\mathcal{A}_{H}: \t{L}M_{\omega, c_{1}} \rightarrow \R$ by
$$\mathcal{A}_{H}(x,\xi) = \int_{S^{1}}H_{t}(x(t))dt -\int_{\D}\xi^{*}\omega.$$
The set of critical points $\t{O}(H)$ of $\mathcal{A}_{H}$ consists of elements $[x,\xi]$ where $\dot{x}(t) = X_{H}(x(t))$. Assume $H$ is non-degenerate, i.e., the graph $\phi_{H}$ intersects the diagonal $\Delta\subset M\times M$ transversely. The Floer complex $\CF(H)$ contains all the terms of the form $\sum_{i\geq 0} k_{i}[x_{i}, \xi_{i}]$ so that $\mathcal{A}_{H}([x_{i}, \xi_{i}]) \to \infty$ as $i \to \infty$ and $k_{i}\in \Q$. This vector space is clearly a module over the Novikov ring $\Lambda_{\omega, c_{1}}$ via the module action $q^{A}.[x,\xi] = [x, \xi \# (-A)]$ where $\xi\# A$ means the concatenation of $\xi$ with any sphere that represents $A$. The Floer complex is graded by $\deg([x,\xi]) = \mathrm{CZ}([x,\xi])$ where the latter is the Conley-Zehnder index \cite{conley-zehnder-83, salamon-zehnder-92, robbin-salamon-maslov-for-paths-93, MR3674984}; the convention is that for a critical point $z$ of a $C^{2}$-small Morse function with trivial capping the Conley-Zehnder index $\mathrm{CZ}([z,u_{\mathrm{triv}}])$ is equal to $\mathrm{ind}(z) - n$ where $\mathrm{ind}(z)$ is the Morse index of $z$. The Floer complex is filtered via the filtration $\mathcal{A}_{H}(\sum k_{i}[x_{i}, \xi_{i}]):= \min\{\mathcal{A}_{H}([x_{i}, \xi_{i}]) : k_{i}\neq 0\}$ and we denote by $\CF^{\geq t}(H)$ the vector space generated by all the elements with filtration bigger than $t$. To define the Floer differential one picks a generic family of compatible almost complex structures $J = \{J_{t}\}_{t\in [0,1]}$ and defines $d[x,\xi] = \sum n([x,\xi], [y,\eta])[y,\eta]$ where the coefficient is the number of isolated unparametrized solutions to the following asymptotic boundary value problem, which can be thought of as a formal positive gradient equation for $\mathcal{A}_{H}$,
\begin{enumerate}
\item $\partial_{s}u(s,t) + J_{t}(\partial_{t}u(s,t) - X_{H}(u(s,t))) = 0$,
\item $u(+\infty, t) = x(t), u(-\infty, t) = y(t),$
\item $[\eta \# u] =[\xi]$.
\end{enumerate}
The Floer complex equipped with its differential is denoted by $\CF(H,J)$ and its homology is denoted by $\HF^{*}(H,J)$. For any real number $t$ we define the filtered Floer cohomology $\HF^{\geq t}(H,J)$ to be the homology of the Floer complex $\CF^{\geq t}(H,J)$. One can extend the definition to all possibly degenerate Hamiltonians $H'$ by letting $\HF(H') =\lim_{n\to \infty} \HF(H_{n}, J)$ where the limit is over any sequence of non-degenerate Hamiltonians $H_{n}$ converging to $H$ in $C^{\infty}$-topology and $J$ is a generic family of compatible almost complex structures, and the limit is via continuation maps, 
$$c_{n}: \HF(H_{n}, J) \rightarrow \HF(H_{n+1}, J);$$ 
the latter is defined by counting isolated solutions to Floer's equation for generic $s$-dependent Hamiltonians $G_{n,s}$ which coincide with $H_{n+1}$ on $s \leq 0$ and with $H_{n}$ on $s \geq 1$.

We will also work the Floer complex with coefficients in $\Lambda_{\K}$ which by definition is the complex $\CF(H,J)\otimes_{\Lambda_{\omega, c_{1}}} \Lambda_{\K}$. Another way to define this complex is to take the vector space consist of the term $\sum_{i\geq 0} \lambda_{i}x_{i}$ where $\lambda_{i}\in \Lambda_{\K}$ and $x_{i}\in O(H)$ are Hamiltonian orbits of $H$, so that $\nu(\lambda_{i}) \to \infty$ as $i \to \infty$; we denote the latter vector space by $\CF(H, J, \Lambda_{\K})$. The latter vector space admits a Floer type differential defined by $dx = \sum_{y}\sum_{u} e^{E(u)}y$ where the first sum is over all Hamiltonian periodic orbits $y\in O(H)$ of $H$ and the second sum is over all isolated infinite cylinders $u$ satisfying conditions $(\mathrm{i})$ and $(\mathrm{ii})$ above, and $E(u)$ is the energy of $u$,
$$E(u) = \int_{\R/\Z}H_{t}(y(t))dt - \int_{\R/\Z}H_{t}(x(t))dt + \int_{\R\times \R/\Z}u^{*}\omega.$$
One can easily check that the two complexes are isomorphic via the map,
$$\CF(H,J) \otimes_{\Lambda_{\omega, c_{1}}} \Lambda_{\K} \rightarrow \CF(H,J,\Lambda_{\K}); T^{r}[x,\xi] \mapsto T^{r + \mathcal{A}_{H}([x,\xi])}x.$$
The complex $\CF(H,J,\Lambda_{\K})$ is also filtered via $\nu(\sum \lambda_{i}x_{i}):= \min\{\nu(\lambda_{i}) : x_{i} \neq 0\}$, and it is $\Z/2\Z$-graded. It is not hard to check that the above isomorphism respects the filtration where one extends the filtration of $\CF(H,J)$ by letting $\mathcal{A}_{H}(T^{r}[x,\xi]) := \mathcal{A}_{H}([x,\xi]) + r.$

\subsubsection{Quantum cohomology and Novikov fields}\phantomsection\label{sec:quantum_homology} This section recalls the construction of the quantum cohomology. The Novikov field $\Lambda_{\mathbb{K}}$ with base field $\mathbb{K}$ is defined by,
$$\Lambda_{\mathbb{K}} = \{\textstyle{\sum} k_{i}T^{r_{i}} : k_{i}\in \mathbb{K}, r_{i}\in \mathbb{R}, r_{i}\to +\infty\}.$$
The base field will be $\Q$ in this paper unless mentioned otherwise. For a discrete subgroup $\Gamma \subset \mathbb{R}$ one defines the Novikov field $\Lambda_{\Gamma}$ by requiring $r_{i}\in \Gamma$. For a monotone symplectic manifold $(M,\omega)$, $[\omega] = \lambda c_{1}$ on $\pi_{2}(M)$ there is an associated discrete subgroup $\Gamma_{\omega}$ of $\mathbb{R}$:
$$\Gamma_{\omega} := \pi_{2}(M)/\ker(\omega),$$
where $[\omega],c_{1}: \pi_{2}(M) \rightarrow \mathbb{R}$ are defined by pairing the cohomology class $[\omega], c_{1}$ with the corresponding homology classes in $\H_{2}(M,\Z)$. The corresponding Novikov field is denoted by $\Lambda_{\omega}:= \Lambda_{\Gamma_{\omega}}$ and is called the monotone Novikov field. The monotone Novikov field is isomorphic to $\mathbb{K}[q^{-1}, q]]$ identifying $T^{\rho}$ with $q$ where $\rho$ is the smallest positive value in $\Gamma_{\omega}$. One defines a grading on the monotone Novikov field by setting $\deg q = 2\rho/\lambda$, which is equal to $2N$ or $-2N$ whenever $\lambda > 0$ or $\lambda < 0$ respectively, where $N$ is the positive generator of $\Gamma_{c_{1}} = \pi_{2}(M) / \ker(c_{1})$. For a general symplectic manifold one considers,
$$\Gamma_{\omega, c_{1}} = \pi_{2}(M) / \ker(\omega) \cap \ker(c_{1}),$$ 
and defines the Novikov ring,
$$\Lambda_{\omega, c_{1}} = \{\textstyle{\sum}_{i\geq 0} k_{i}q^{A_{i}} : k_{i}\in \mathbb{K}, A_{i}\in \Gamma_{\omega, c_{1}}, \lim_{i\to \infty}\omega(A_{i})= +\infty\}.$$
There is a (non-injective) algebra map $\Lambda_{\omega,c_{1}}\rightarrow \Lambda_{\K}$ sending $q^{A}$ to $T^{\omega(A)}$. We define the graded Novikov ring by $\Lambda_{\omega,c_{1},*} = \oplus_{d} \Lambda_{\omega,c_{1},d}$ where 
$$\Lambda_{\omega, c_{1},d} = \{\textstyle{\sum} k_{i}q^{A_{i}} : k_{i}\in \mathbb{K}, A_{i}\in \Gamma_{\omega, c_{1}}, \omega(A_{i})\to +\infty, 2c_{1}(A_{i}) = d\}.$$
One can embed $\Lambda_{\omega,c_{1},*}$ into the following universal graded Novikov ring,
$$\Lambda_{\mathrm{univ}} = \{\textstyle{\sum} k_{ij}s^{i}t^{j} : k_{ij}\in \mathbb{K}, i\in \mathbb{R},j\in \Z, i\to +\infty, j \text{ bounded}\}=\Lambda_{\K}[t,t^{-1}],$$
by mapping $q^{A} \mapsto s^{\omega(A)} t^{c_{1}(A)}$ where $\abs{t}=2$ and $\abs{s}=0$. Non-Archimedean valuation on an algebra $Q$ over a Novikov ring/field $\Lambda$ is a function $\nu: Q \rightarrow \mathbb{R}\cup \{\infty\}$ satisfying:
\begin{enumerate}
\item $\nu(x) = \infty$ if and only if $x = 0$.
\item $\nu(\lambda x) = \nu(x) + \nu(\lambda); \forall x\in Q, \lambda \in \Lambda$.
\item $\nu(x + y) \geq \min\{\nu(x), \nu(y)\}; \forall x,y\in Q$.
\end{enumerate}

The following lemma is proved in \cite[Proposition 2.1]{MR1979584}:
\begin{lemma}\phantomsection\label{lem:char_exp}
Let $\nu: \Lambda \rightarrow \mathbb{R} \cup \{+\infty\}$ be a valuation defined on a ring $\Lambda$. If $\nu(x) > \nu(y)$ for some $x,y\in \Lambda$ then $\nu(x + y) = \nu(y).$
\end{lemma}

The field $\Lambda_{\K}$ admits the valuation $\nu(\textstyle{\sum} k_{i}T^{r_{i}}) = \min\{r_{i}: k_{i} \neq 0\}.$ For any real number $r$ we define $\Lambda_{\K}^{r}$ to be the set of elements $\lambda\in \Lambda_{\K}$ with $\nu(\lambda) \geq r$. For every $r\in \R$, $\Lambda_{\K}^{r}$ is a module over $\Lambda_{\K}^{0}$ and for $r \geq  0$ it is an ideal of $\Lambda_{\K}^{0}$. One can also define a valuation map on the ring $\Lambda_{\omega, c_{1}}$, still denoted by $\nu$, and it will be defined by $\nu(\sum k_{i}q^{A_{i}}) = \min\{\omega(A_{i}) : k_{i}\neq 0\}$. The valuation one gets by pulling back the valuation on $\Lambda_{\K}$ via the algebra map $\iota: \Lambda_{\omega, c_{1}} \rightarrow \Lambda_{\K}$ is bigger in general.

The quantum cohomology \cite{mcduff-salamon-12} of a symplectic manifold is the ordinary singular cohomology with coefficients in the Novikov ring $\Lambda_{\omega, c_{1}}$:
$$\QH^{*}(M,\mathbb{K}) = \H^{*}(M, \mathbb{K}) \otimes_{\K} \Lambda_{\omega, c_{1}},$$
The valuation $\nu$ on $\Lambda_{\omega, c_{1}}$ induces a valuation on the quantum cohomology that is defined by $\nu(\textstyle{\sum}\lambda_{i}a_{i}) := \min\{\nu(\lambda_{i}): a_{i} \neq 0\}.$ The quantum cohomology is graded by defining $\deg(aq^{A})$ to be $\deg(a) + 2c_{1}(A)$. We will be also working with the quantum cohomology with coefficients in $\Lambda_{\K}$ which is simply defined by $\QH^{*}(M,\Lambda_{\K}) = \QH^{*}(M,\K) \otimes_{\Lambda_{\omega, c_{1}}}\Lambda_{\K}$ where we think of $\Lambda_{\K}$ as a module over $\Lambda_{\omega, c_{1}}$ via the algebra map $\iota: \Lambda_{\omega,c_{1}} \rightarrow \Lambda_{\K}$. There is also a valuation on $\QH^{*}(M,\Lambda_{\K})$ defined similarly.

\subsubsection{PSS isomorphism}\phantomsection\label{sec:pss_iso}
For a closed symplectic manifold $(M,\omega)$ there is an isomorphism between quantum cohomology $\QH(M)$ and Floer cohomology $\HF(H)$ for any smooth Hamiltonian $H$, the isomorphism is called PSS-isomorphism \cite{MR1432464}. The $\pss$ maps is roughly defined as follows. One picks a Morse function $f:M\rightarrow \R$ and for every critical point $z\in \mathrm{Crit}(f)$ one defines $\pss(z) = \sum n(z,[x,u])[x,u]$ where the coefficient is the number of isolated solutions to the following asymptotic boundary value problem,
\begin{enumerate}
\item $w:\R\times S^{1} \rightarrow M$ satisfying $(dw - X_{\mathfrak{a}}\circ w)^{(0,1)} = 0$ where $\mathfrak{a}\in \Omega^{1}(\R\times S^{1}, C^{\infty}(M))$ is a Hamiltonian connection one form that is of the form $H_{t}dt$ on $s \leq 0$ and vanishes on $s\geq 1$.
\item $w(-\infty, t) = x(t)$ and $w(+\infty,t) \in W^{s}(z)$ where $W^{s}(z)$ is the stable manifold of $z$; note that by removable singularity theorem $w$ extends to $\C$ if we identify $\R\times S^{1}$ with $\C^{\times}$ via $(s,t)\mapsto e^{-2\pi(s + it)}$.
\item $w = u$ as capping of $x$.
\end{enumerate}
The moduli space of cylinders satisfying the above conditions is a smooth manifold for generic data $(H, J, \mathfrak{a})$ and its dimension is equal to
\begin{equation}\phantomsection\label{eq:bib}
\mathrm{CZ}([x,u]) + n -\mathrm{codim}(W^{s}(z)) = \mathrm{CZ}([x,u])+n - \mathrm{ind}(z).
\end{equation}
Then, the isomorphism, up to identifying the singular cohomology of $M$ with its Morse cohomology, will be as follows,
$$\pss_{H}: \QH^{*}(M,\K) \rightarrow \HF^{* - n}(H, J);$$
One can also define a PSS-isomorphism $\pss_{H,\Lambda_{\K}}$ between the quantum cohomology $\QH(M, \Lambda_{\K})$ and the Floer cohomology $\HF(H,J, \Lambda_{\K})$ just by linearly extending the coefficients.

\subsubsection{Hamiltonian spectral invariants}\phantomsection\label{sec:spectral_invariants}
Given a class $a\in \HF(H,J)$ we define its spectral invariant,
$$c(a, H):= \sup_{t}\{a\in \mathrm{Im}\big(\HF^{\geq t}(H) \rightarrow \HF(H)\big)\},$$
where the map is induced by the inclusion of the sub-complex $\CF^{\geq t}(H,J)$ into the full complex $\CF(H,J)$. For a quantum cohomology class $a\in \QH(M, \K)$ one simply defines $c(a, H):= c(\pss_{H}(a), H)$. One can similarly define the spectral invariants $c_{\Lambda_{\K}}(a, H)$ of classes $a\in \HF(H,J, \Lambda_{\K})$ using its own filtration function $\nu$ instead of $\mathcal{A}_{H}$. Moreover, for classes $a\in \QH(M,\Lambda_{\K})$ one defines their spectral invariants $c_{\Lambda_{\K}}(a, H)$ to be the invariant $c_{\Lambda_{\K}}(\pss_{H,\Lambda_{\K}}(a), H)$. It is well-known, see \cite[Proposition 2.4]{mak-sun-umut-24} and \cite[\S7]{MR3087390}, that for a quantum cohomology class $a\in \QH(M,\K)$ of pure degree one has,
$$c(a, H) = c_{\Lambda_{\K}}(\iota(a), H),$$
where $\iota: \QH(M,\K) \rightarrow \QH(M,\Lambda_{\K})$ is the obvious coefficient change map. The spectral invariants satisfy the properties listed below:
\begin{enumerate}
\item $c_{\Lambda_{\K}}(\alpha;H)\in \mathrm{Spec}(H)$ for every $\alpha\in \QH(M, \K)$ and Hamiltonian $H$ when $(M,\omega)$ is rational or $H$ is non-degenerate.
\item $c_{\Lambda_{\K}}(\alpha * \beta, H \# G) \geq c_{\Lambda_{\K}}(\alpha, H) + c_{\Lambda_{\K}}(\beta, G)$.
\item $|c_{\Lambda_{\K}}(\alpha; H) - c_{\Lambda_{\K}}(\alpha;K)| \leq \int_{0}^{1}\max_{x\in M} |H_{t}(x) - K_{t}(x)|$.
\item $c_{\Lambda_{\K}}(\lambda a; H) = c_{\Lambda_{\K}}(a; H) + \nu(\lambda)$ where $\lambda\in \Lambda_{\K}$.
\end{enumerate}
It follows from property $(\mathrm{iii})$ that the spectral invariants can be defined for continuous Hamiltonian functions. The spectral pseudo-norm of a Hamiltonian $H$ is defined by 
$$\gamma(H) := -c(H) - c(\bar{H}),$$ 
where $c(G)$ will always be $c_{\Lambda_{\K}}(1,G)$ where $1\in \QH(M,\Lambda_{\K})$ is the unit element. An important property of the spectral invariants that will be useful later is called the energy-capacity inequality stating that if $H$ and $G$ are two Hamiltonian diffeomorphisms of a closed symplectic manifold generating $\phi_{H}$ and $\phi_{G}$ so that $\phi_{H}(\mathrm{supp}(G)) \cap \mathrm{supp}(G) = \emptyset$ then one has $c(G) \leq \gamma(H)$. For a given open set $U \subset M$ we define, 
$$c(U):=\inf \{c(G) :\mathrm{supp}(G)\Subset U\}.$$
According to the above discussion if $U$ is a displaceable open set then $c(U)$ will be a finite number. For a compact subset $K$ we define $c(K):= \sup c(U)$ where the supremum is over all neighborhoods $U$ of $K$.

A Poincaré duality property holds for the Hamiltonian spectral invariants \cite{MR1979584} which works as follows: for a class $a\in \QH(M, \K)$,
$$c_{\Lambda_{\K}}(a, \bar{H}) = -\sup\{c_{\Lambda_{\K}}(b, H) : \pi\circ \Pi(a, b) \neq 0\},$$
where $\bar{H} = -H\circ\phi_{H,t}$ and $\phi_{H,t}$ is the Hamiltonian flow of $H$, the supremum is over quantum cohomology classes $b$ that pair non-trivial with $a$ where the pairing $\Pi(a,b)$ is defined to be the coefficient of the $\mathrm{pd}([\mathrm{pt}])$ in the quantum cup product $a * b$ and $\pi:\Lambda_{\K}\rightarrow \K$ takes $\lambda$ to the coefficient of $T^{0}$; see \cite[\S2.6]{MR1979584} for details. In particular, if a quantum cohomology class $b$ pairs non-trivially with the unit $\pi \circ \Pi(b,1) \neq 0$ then $\nu(b)\leq 0$.

Let $H$ be a time independent Hamiltonian function on $M$. We define the homogenized spectral invariant \cite{MR2208798} of $H$ by
$$\mu(H) := \lim_{k\to \infty}\frac{c(kH)}{k}.$$
It easily follows from the triangle inequality that $\mu(H) \geq c(H)$.

\subsubsection{Heavy and super-heavy sets}\phantomsection\label{sec:heavy_super-heavy}
A compact subset $K\subset M$ is called heavy if for every time independent Hamiltonian function $H$ one has $\mu(H)\leq \sup_{K}H$ and it is called super-heavy if for every time independent Hamiltonian function $H$ one has $\mu(H) \geq \inf_{K}H$. It is easy to show that a compact set $K$ is heavy if and only if for every time independent Hamiltonian $H$ it holds $c(H) \leq \sup_{K}H$. A similar statement does not hold for super-heavy sets, for instance consider the Hamiltonian $H: S^{2} \rightarrow \R$ defined by $H(p) = \eps z(p)$ where $1 \gg \eps > 0$ is a small number and $z: S^{2}\rightarrow [-1,1]$ is the height function. Then it is clear that $c(H) = -\eps$ while $\min_{K}H = 0$ for $K$ being the upper hemisphere that is a super-heavy set. The following is shown in \cite[Proposition 4.1]{MR2507748}.

\begin{lemma}\phantomsection\label{lem:heav_supheavy_eq}
Let $K \subset M$ be a compact subset. Then,
\begin{enumerate}
\item $K$ is heavy if and only if $H \geq 0 \text{ and } H|_{K}\equiv 0 \implies \mu(H) = 0$.
\item $K$ is super-heavy if and only $H \leq 0 \text{ and } H|_{K}\equiv 0 \implies \mu(H) = 0$
\end{enumerate}
\end{lemma}

\subsection{Properties of the relative symplectic cohomology}\phantomsection\label{rel_symp_cohom}
We recall the construction of the relative symplectic cohomology for a compact subset introduced in \cite{varolgunes-rel-symp-hom-21}. Let $K\subset M$ be a compact subset. First we define an acceleration for $(M,K)$. This is a sequence of time dependent Hamiltonian functions $\{H_{i}\}_{i\geq 1}$, that are one-periodic in time, so that $H_{i}\leq H_{i+1}$ holds pointwise, $H_{i}|_{K\times \R/\Z} < 0$ for all $i\geq 1$, $H_{i}|_{K} \to 0$ as $i \to \infty$, and finally $H_{i}|_{M\backslash K} \to \infty$ as $i \to \infty$ where the convergences are pointwise. The acceleration data includes choices of monotone homotopies $H_{i,s}$ so that $H_{i,s} = H_{i}$ for $s\leq 0$ and $H_{i,s} = H_{i+1}$ for $s \geq 1$. Given an acceleration data $(\{H_{i}\}_{i\geq 1}, \{H_{i,s}\}_{i\geq 1})$ we consider the Floer complexes $\CF(H_{i}, J_{i}, \Lambda_{\K})$ equipped with a Floer differential, defined in \S\ref{sec:abs_ham_floer_theory}, that we denote by $d_{i}$, where $\{J_{i}\}$ is a sequence of generic almost complex structures. There are also continuation maps $h_{i}: \CF(H_{i}, J_{i}, \Lambda_{\K}) \rightarrow \CF(H_{i+1}, J_{i+1}, \Lambda_{\K})$ induced by the monotone homotopies $H_{i,s}$ for $i \geq 1$. Consider the following $\Z/2\Z$-graded vector space,
$$\mathrm{tel} = \oplus_{i\geq 1}\big(\CF(H_{i}, J_{i}, \Lambda_{\K})\oplus \CF(H_{i}, J_{i}, \Lambda_{\K})[1]\big).$$
A general element of $\mathrm{tel}$ will be denoted by $x = (x_{1}, x_{1}', x_{2}, x_{2}', \dots)$ where all but finitely many terms are zero and $x_{i}\in \CF(H_{i}, J_{i}, \Lambda_{\K})$ and $x_{i}'\in \CF(H_{i}, J_{i}, \Lambda_{\K})[1]$. We define a $\Lambda_{\K}$-linear differential $\delta$ on $\mathrm{tel}$ by,
$$\delta(x_{j}):= (-1)^{k}d_{j}x_{j} \in \CF^{k + 1}(H_{j}, J_{j}, \Lambda_{\K}), \text{ where } x_{j}\in \CF^{k}(H_{j}, J_{j}, \Lambda_{\K}),$$
and if $x_{j}'\in \CF^{k}(H_{j}, J_{j}, \Lambda_{\K})[1]$ then $\delta(x_{j}')$ is defined by,
$$\begin{aligned}
\delta (x_{j}') &= \big((-1)^{k}x_{j}', (-1)^{k+1}d_{j}x_{j}', (-1)^{k+1}h_{j}x_{j}'\big)\\
&\in \CF^{k}(H_{j}, J_{j}, \Lambda_{\K}) \oplus \CF^{k + 1}(H_{j}, J_{j}, \Lambda_{\K})[1] \oplus \CF^{k+ 1}(H_{j+1}, J_{j+1}, \Lambda_{\K}).
\end{aligned}$$
The complex $\mathrm{tel}$ comes with a valuation function that is defined by,
$$\nu((x_{1}, x_{1}', \dots)) := \min\{\nu(x_{i}), \nu(x_{i}') ; i\geq 1\},$$
and the differential $\delta$ increases the filtration; note that both $d_{i}, h_{i}$ increase the corresponding filtration on the involved Floer complexes; see \S\ref{sec:abs_ham_floer_theory}. One defines a norm on the vector space $\mathrm{tel}$ by $\abs{x} := e^{-\nu(x)}$ and a distance function $d_{\mathrm{ev}}(x,y):= \abs{x - v}$. We consider the completion $\hat{\mathrm{tel}}$ of the vector spaces $\mathrm{tel}$ which will be consist of infinite sums $\sum_{i\geq 1}(x_{i} + x_{i}')$ so that $\nu(x_{i}), \nu(x_{i}') \to \infty$ as $i \to \infty$; note that $\nu(0) = +\infty$ and so $x_{i},x_{i}'$ are allowed to be zero. Finally, we define the relative symplectic cohomology of the pair $(M,K)$ to be the homology of the complex $(\hat{\mathrm{tel}}, \delta)$ and denote it by $\SH_{M}(K, \Lambda_{\K})$. One can define this invariant similarly using the Novikov coefficient ring $\Lambda_{\K}^{0}$ and the corresponding cohomology will be denoted by $\SH_{M}(K, \Lambda_{\K}^{0})$. See \cite{varolgunes-rel-symp-hom-21} for well-definedness of this invariant, i.e., that it does not depend on all the choices made in it definition. One can check that $\SH_{M}(K, \Lambda_{\K}) = \SH_{M}(K, \Lambda_{\K}^{0}) \otimes_{\Lambda_{\K}^{0}} \Lambda_{\K}$. We mention a few important properties of the relative symplectic cohomology and refer to \cite{varolgunes-rel-symp-hom-21} for further discussions. 

\subsubsection{Displaceability} If $K \subset M$ is a displaceable subset, i.e., there is a Hamiltonian diffeomorphism $\phi$ of $M$ so that $\phi(K) \cap K = \emptyset$, then $\SH_{M}(K, \Lambda_{\K}) = 0$.

\subsubsection{Unital algebra}\label{sec:unital_alg} It is shown in \cite{MR4548628} that the relative symplectic cohomology $\SH_{M}(K, \Lambda_{\K})$ admits the structure of a graded commutative unital $\Lambda_{\K}$-algebra. In particular, it admits a product structure which we denote by $*_{K}$, or by $*$ if it is clear from the context, and a unit which we denote by $1_{K}$. They define the unit by
$$1_{K}:= (C_{s}^{K})^{-1}(1_{K,s}),$$
where $1_{K,s}\in \SH_{M}(K,s, \Lambda^{0}_{\K})\subset \SH_{M}(K,s,\Lambda_{\K})$ and the latter is the raised relative symplectic cohomology \cite[\S5]{Tonkonog-Varolgunes-23} defined by an acceleration data $\{G_{i}\}_{i\geq 1}$ that are point-wise positive and converge to $s >0$ on $K$ and infinity on $M\backslash K$. The class $1_{K,s}$ is equal to $[(u_{1}, 0,0,\dots)]$ where $u_{1}$ is defined by counting rigid PSS Floer disks from zero Hamiltonian to $G_{1}$; see \cite[\S3.4]{Tonkonog-Varolgunes-23} for a precise algebraic definition of $1_{K,s}$. The maps 
$$C_{s}^{K}: \SH_{M}(K,\Lambda^{0}_{\K}) \rightarrow \SH_{M}(K,s,\Lambda^{0}_{\K})$$
are induced by the continuation maps $\HF(G_{i}-s,\Lambda^{0}_{\K})\rightarrow \HF(G_{i}, \Lambda^{0}_{\K})$ which basically are multiplication by $T^{s}$; the groups $\HF(G_{i}-s,\Lambda^{0}_{\K})$ and $\HF(G_{i}-s,\Lambda^{0}_{\K})$ are identified by mapping one generator to itself via a map which we denote by $Sh_{s}$, see \cite[Lemma 5.9]{Tonkonog-Varolgunes-23}. The continuation maps $C_{s}^{K}$ become isomorphisms after localizations by tensoring with $\Lambda_{\K}$, so by $(C_{s}^{K})^{-1}$ we mean the inverse of $C_{s}^{K}$ after localization which is basically multiplication by $T^{-s}$. They satisfy the following useful properties that we will use in \S\ref{sec:cont_nov_tor}:
\begin{enumerate}
\item $C_{s_{1}+s_{2}}^{K} = C_{s_{1},s_{1}+s_{2}}^{K}\circ C_{s_{1}}^{K}; s_{1},s_{2}>0$; \cite[Lemma 5.8]{Tonkonog-Varolgunes-23},
\item $C^{K}_{s}(r_{K}(y)) = r_{K}(C_{s}^{M}(y)); y\in \SH_{M}(M, \Lambda^{0}_{\K})$; \cite[Lemma 5.24]{Tonkonog-Varolgunes-23},
\item $1_{K,s} *_{s} x = C_{s,2s}^{K}(x); x\in\SH_{M}(K,s,\Lambda^{0}_{\K})$; \cite[Corollary 5.19]{Tonkonog-Varolgunes-23},
\item $C_{s_{1},s_{2}}^{K}(1_{K,s_{1}}) = 1_{K,s_{2}}; s_{2}>s_{1}$; \cite[Lemma 5.17]{Tonkonog-Varolgunes-23},
\item $C_{0,s}^{K} = T^{s} Sh_{s}, \forall s > 0$; \cite[Lemma 5.9]{Tonkonog-Varolgunes-23},
\end{enumerate}
where $C_{s,s'}^{K}:\SH_{M}(K,s,\Lambda^{0}_{\K})\rightarrow \SH_{M}(K,s',\Lambda^{0}_{\K})$ is defined similarly for every $s'>s>0$, and $r_{K}$ is the restriction map.

The product structure is defined as follows:
$$x * y := (C_{2s}^{K})^{-1}(C_{s}^{K}(x) *_{s} C_{s}^{K}(y))$$
where $x,y\in \SH_{M}(K,\Lambda_{\K})$ and the product
$$*_{s}: \SH_{M}(K,s,\Lambda^{0}_{\K})\otimes \SH_{M}(K,s,\Lambda^{0}_{\K})\rightarrow \SH_{M}(K,2s,\Lambda^{0}_{\K})$$
is defined by counting rigid solutions to a curvature zero Floer equation on the pair of pants product with positive asymptotics being $G_{i}$ and the negative asymptotic being $2G_{i}$.

\subsubsection{Canonical PSS maps}\label{sec:pas_iso} One can also show that there are canonical PSS-maps $\pss_{K}: \QH(M, \Lambda_{\K}) \rightarrow \SH_{M}(K, \Lambda_{\K})$ that are unital and respect the $\Lambda_{\K}$-algebra structures and factor through the compositions $\QH(M, \Lambda_{\K}) \rightarrow \SH_{M}(M, \Lambda_{\K}) \rightarrow \SH_{M}(K, \Lambda_{\K})$ where the second map is the restriction map \cite[Theorem 2.20]{mak-sun-umut-24}. 

\subsubsection{Restriction maps} For every two compact subsets $K_{0}\subset K_{1}$ there are canonical restriction maps $r:\SH_{M}(K_{1}, \Lambda^{0}_{\K})\rightarrow \SH_{M}(K_{0}, \Lambda^{0}_{\K})$ satisfying the pre-sheaf properties; see \cite[Proposition 3.3.3]{varolgunes-rel-symp-hom-21}.

\subsubsection{Quantum cohomology isomorphism}\label{sec:quant_cohom_iso} For $K = M$ one has $\SH_{M}(M, \Lambda^{0}_{\K}) \cong \H^{*}(M,\K)\otimes \Lambda^{>0}_{\K}$ as two $\Z/2$-graded modules over $\Lambda^{0}_{\K}$ where
$$\Lambda^{>0}_{\K}:= \{\lambda \in \Lambda^{0}_{\K}: \nu(\lambda)>0\}.$$
\subsubsection{Poisson commuting and Mayer-Vietoris sequence} Let $K_{0},K_{1}\subset M$ be two compact subsets. We say that $K_{0},K_{1}$ are Poisson-commuting if there are smooth functions $f_{0},f_{1}:M\rightarrow \R$ with $\{f_{0},f_{1}\} = 0$ and that
$$K_{0} = f_{0}^{-1}(0), K_{1} = f_{1}^{-1}(0).$$
Suppose $K_{0},K_{1}$ are Poisson-commuting. Then, there is a long exact sequence \cite{MR4548628} of relative symplectic cohomologies:
$$\begin{aligned}
\dots\overset{\delta}\longrightarrow \SH^{*}_{M}(K_{0}\cup K_{1}, \Lambda^{0}_{\K})&\overset{r}\longrightarrow \SH_{M}^{*}(K_{0}, \Lambda^{0}_{\K})\oplus \SH_{M}^{*}(K_{1}, \Lambda^{0}_{\K})\\
&\overset{\rho}\longrightarrow \SH^{*}(K_{0}\cap K_{1}, \Lambda^{0}_{\K})\\
&\overset{\delta}\longrightarrow \SH^{*+1}(K_{0}\cup K_{1}, \Lambda^{0}_{\K}) \overset{r}\longrightarrow \dots,
\end{aligned}$$
where $r$ is the restriction map, $\delta$ is the connecting morphism, and $\rho$ is the difference of the corresponding restriction maps.

\subsubsection{Stability}\phantomsection\label{sec:stability} Let $K\subset M$ be a compact subset. We say that $K$ is nearly $\SH$-visible if for every domain $U$ containing $K$ in its interior one has $\SH_{M}(U,\Lambda_{\K})\neq 0$. It was shown in \cite[Corollary 3.8]{mak-sun-umut-24} that nearly $\SH$-visible compact set is indeed an $\SH$-visible compact set, i.e., $\SH_{M}(K,\Lambda) \neq 0$. This immediately follows from \cite[Theorem 1.7]{mak-sun-umut-24} which states that $K$ is heavy if and only if $\SH_{M}(K,\Lambda_{\K})\neq 0$.

\subsubsection{Uniform Novikov torsion}\label{sec:228} Suppose $K\subset M$ is a compact set with $$\SH_{M}(K,\Lambda_{\K}) = \SH_{M}(K,\Lambda^{0}_{\K})\otimes_{\Lambda^{0}_{\K}}\Lambda_{\K} = 0.$$
Then, there exists a constant $D> 0$ so that for every $x\in \SH_{M}(K,\Lambda^{0}_{\K})$ one has $T^{D}x = 0$. To see this, fix $s>0$. Consider the element 
$ e_{K}(s) = r_K(1 \otimes T^s) \in SH_M(K,\Lambda^0_{\K}),$
where $1 \otimes T^s \in SH_M(M,\Lambda^0_{\K})$, cf. \cite[\S2.3]{MR4808384}. Since $SH_M(K,\Lambda)=0$, there exists $d >0$ such that 
$T^d e_K(s)=0.$ It is shown in the proof of Lemma \ref{lem:torsion_vs_almost_units} below that
$$1_{K,s} = Sh_{s}(e_{K}(s));$$
Since $T^{d}e_{K}(s) = 0$, we get that $T^{d} 1_{K,s} = 0$. Then,
\begin{equation}\label{eq:ind2}
T^{s+d}Sh_{2s}(x) = T^{d}C_{s,2s}^{K} \circ Sh_{s}(x) = T^{d}1_{K,s} *_s Sh_{s}(x)=0;
\end{equation}
see the properties in \S\ref{sec:unital_alg}. Since the shift maps $Sh_{s}$ are $\Lambda^{0}_{\K}$-linear isomorphisms we conclude $T^{s + d}\SH_{M}(K, \Lambda_{\K}^{0}) = 0$. See the proof of Lemma \ref{lem:torsion_vs_almost_units} for a similar argument. A different proof of this uses almost units \cite[\S2.3]{MR4808384} and appears in \cite{DGF}.

\subsubsection{Chain level product} Indeed, for a given compact subset $K\subset M$ one can construct a chain complex $C_{K}$ that is a torsion-free $\Lambda_{\K}^{0}$-module with a product structure, and with a unit 
$$e_{K}\in \H(C_{K}\otimes_{\Lambda^{0}_{\K}} \Lambda_{\K}),$$ 
and is complete with respect to the norm induced by $\nu$ and it satisfies the following,
\begin{enumerate}
\item there is a preferred isomorphism $\iota_{K}: \SH_{M}(K,\Lambda_{\K}^{0}) \rightarrow \H(C_{K})$ as $\Z/2\Z$-graded $\Lambda_{\K}^{0}$-algebras.
\item If $H$ is a non-degenerate Hamiltonian on $M$ so that $H|_{K}< 0$, then there is a chain map $c_{H}: \CF(H, J, \Lambda_{\K}^{0}) \rightarrow C_{K}$ such that its induced map on homologies equals the composition $\HF(H, J, \Lambda_{\K}^{0}) \rightarrow \SH_{M}(K, \Lambda_{\K}^{0}) \rightarrow \H(C_{K})$ where the second map is $\iota_{K}$.
\end{enumerate}
The existence of such a chain complex immediately follows from \cite[Theorem 1.4]{MR4756849}, see also \cite[Theorem 2.24]{mak-sun-umut-24}. Such a complex naturally induces a valuation function on the complex $C_{K}\otimes_{\Lambda_{\K}^{0}} \Lambda_{\K}$ that is defined by,
$$\nu(x) :=-\inf\{r\in \R : T^{r}x\in \iota(C_{K})\},$$
where $\iota: C_{K}\rightarrow C_{K}\otimes_{\Lambda_{\K}^{0}} \Lambda_{\K}$ is the inclusion. Denoting by $\circ_{K}$ the product structure on $C_{K}$, the following holds:
\begin{enumerate}
\item $\nu(x\circ_{K}y) \geq \nu(x) + \nu(y)$.
\item $\nu(dx) \geq \nu(x)$.
\item $\nu(\lambda x) =\nu(x) + \nu(\lambda)$.
\item $\nu(x + y)\geq \min\{\nu(x), \nu(y)\}$.
\end{enumerate}

The following lemmas that were have proved in \cite[Lemma 3.1]{mak-sun-umut-24}, \cite[Theorem 3.3]{mak-sun-umut-24} and \cite[Theorem 3.5]{mak-sun-umut-24} respectively, will be crucial in the proof of our main theorems.
\begin{lemma}\phantomsection\label{lem:pos_spec_inv_unit_vanish}
Let $x\in C_{K}$ be a degree zero chain that represents the unit $e_{K}\in \H(C_{K} \otimes_{\Lambda^{0}_{\K}} \Lambda_{\K})$. Then $\nu(x) \leq 0$ unless $e_{K} = 0$.
\end{lemma}
\begin{proof}
There is a chain $y\in C_{K}$ so that $x- x^{2} = dy$. Multiplying both sides by $x^{k-1}$ we get $x^{k} - x^{k+1} = d(x^{k-1}y)$ for all $k \geq 1$. Adding up all these identities one gets $x=  d(\sum_{k\geq 0}x^{k}y)$. If $\nu(x)>0$ then $\sum_{k\geq 0}x^{k}y$ is a valid element of $C_{K}$ since $\nu(x^{k}) \to \infty$ as $k\to \infty$. This implies that $e_{K} = 0$. So either $\nu(x)\leq 0$ or $e_{K} = 0$.
\end{proof}
\begin{lemma}\phantomsection\label{lem:pos_spec_inv_zero_sh}
Let $K \subset M$ be a compact subset and $H$ be a time independent Hamiltonian so that $H|_{K} \equiv  0$. If $c(H) > 0$ then $\SH_{M}(K, \Lambda_{\K}) = 0$.
\end{lemma}
\begin{proof}
One can find a non-degenerate Hamiltonian $H'$ so that $H'|_{K} < 0$ and $c(H') > 0$. Let $c_{H'}: \CF(H', J,\Lambda_{\K}^{0}) \rightarrow C_{K}$ be the map as in item $(\mathrm{ii})$ above. Given the identity $\iota_{K} \circ \pss_{K}(1) = c_{H'}\circ\pss_{H', \Lambda_{\K}}(1)$, to show that $\SH_{M}(K,\Lambda_{\K}) = 0$ it is enough to show that $c_{H'}(\pss_{H',\Lambda_{\K}}(1)) = 0$; note that $\iota_{K}: \SH_{M}(K, \Lambda_{\K}) \rightarrow \H(C_{K}\otimes_{\Lambda^{0}_{\K}} \Lambda_{\K})$ is an unital isomorphism. Let $x\in \CF(H', J,\Lambda_{\K})$ be a representative of $\pss_{H',\Lambda_{\K}}(1)$ with $\nu(x) >0$ that exists because $c(H') > 0$. Since $\nu(c_{H'}(x)) \geq \nu(x) > 0$ it follows from Lemma \ref{lem:pos_spec_inv_unit_vanish} that the unit $e_{K}\in \H(C_{K})$ is equal to zero and hence $c_{H'}(\pss_{H',\Lambda_{\K}}(1)) = e_{K} = 0$.
\end{proof}

\section{Proofs}\phantomsection\label{sec:proofs}
\subsection{Proof of the main theorem}\phantomsection\label{sec:proofs_mainthm}
Here we prove the main theorem of the paper that compares the Novikov torsion of the relative symplectic homology of a compact subset of an arbitrary closed symplectic manifold $M$ with its spectral capacity.
\begin{theorem}\phantomsection\label{thm:finite_cap_zero_sh}
Let $K\subset M$ be any compact subset of any closed symplectic manifold $M$. If the spectral capacity of $K$ is finite then $\SH_{M}(K,\Lambda_{\K}) = 0$.
\end{theorem}
\begin{proof}
Suppose that the spectral capacity of $K$ is finite, i.e.,
$$c(K) = \sup_{K\subset U}\inf\{c(G) : \mathrm{supp}(G)\Subset U\} >- \infty,$$
where the supremum is over all open neighborhood of $K$. To show that $\SH_{M}(K, \Lambda_{\K}) = 0$ it is enough to show that there exists a time independent Hamiltonian $H$ so that $H|_{K} \equiv 0$ and $c(H) > 0$; see Lemma \ref{lem:pos_spec_inv_zero_sh}. Let $H \equiv A$ be a constant Hamiltonian equal to a large enough positive number $A$. Let $\beta$ be a cut-off function that vanishes on $U$ and is equal to $1$ outside of a small neighborhood of $U$ where $U$ is small open neighborhood of $K$ with $c(U) >- \infty$. Then, we have,
$$\begin{aligned}
c(\beta H) &= c\big(\beta H \# (1-\beta)H\# \overline{(1-\beta)H}\big) \\
&\geq c(H) + c(\overline{(1 -\beta) H})\\
&= A + c(\overline{(1 -\beta) H}) > 0,
\end{aligned}$$
where the last inequality is due to the fact $(1-\beta)H$ is supported in a sufficiently small neighborhood $U$ of $K$ where the spectral capacity is bounded from below by a constant $C$ and one can choose $A > -C$.
\end{proof}
\begin{theorem}\phantomsection\label{thm:shzero_fin_cap}
Let $(M,\omega)$ be any closed symplectic manifold and $K\subset M$ be any compact subset. If $\SH_{M}(K,\Lambda_{\K}) = 0$ then the spectral capacity of $K$ is finite.
\end{theorem}
\begin{proof}
By the stability property of the relative symplectic cohomology discussed in \S\ref{rel_symp_cohom} we know that small enough neighborhoods of $K$ also have vanishing relative symplectic cohomologies. Let $f:M\rightarrow \R$ be a smooth function so that $f\geq 0$ and $f^{-1}(0) = K$. Pick numbers $0 < a < b$ small enough so that $\SH_{M}(K_{b}, \Lambda_{\K}) = 0$ where
\begin{equation}\label{eq:def_of_Ka}
K_{c}:=f^{-1}([0,c]), \forall c\in \R_{\geq 0}.
\end{equation}
Define $K_{a,b} = K_{b}\backslash \mathrm{int}(K_{a})$ and let $L_{a} = M\backslash \mathrm{int}(K_{a})$. Consider the covering $M = K_{b}\cup L_{a}$ by the two Poisson-commuting compact sets $K_{b}$ and $L_{a}$. As $K_{a,b}\subset K_{b}$ one also has $\SH_{M}(K_{a,b}, \Lambda_{\K}) = 0$. Let $D>0$ be a constant so that
\begin{equation}\phantomsection\label{eq:uniform_torsion}
T^{D}\SH_{M}(K_{a,b}, \Lambda^{0}_{\K}) = 0;
\end{equation}
see the uniform Novikov torsion property in \S\ref{rel_symp_cohom}. From the Mayer-Vietoris sequence over the ring $\Lambda^{0}_{\K}$
$$\overset{\delta}\longrightarrow\SH_{M}(M,\Lambda^{0}_{\K})\overset{r}\longrightarrow \SH_{M}(K_{b},\Lambda^{0}_{\K}) \oplus \SH_{M}(L_{a}, \Lambda^{0}_{\K})\overset{\rho}\longrightarrow \SH_{M}(K_{a,b},\Lambda^{0}_{\K})\overset{\delta}\longrightarrow$$
and the vanishing of $\SH_{M}(K_{a,b}, \Lambda_{\K})$ and $\SH_{M}(K_{b},\Lambda_{\K})$ it follows that 
\begin{equation}\phantomsection\label{eq:rest_iso}
\SH_{M}(M,\Lambda_{\K})\overset{r}\longrightarrow \SH_{M}(L_{a}, \Lambda_{\K})
\end{equation}
is an isomorphism. 

Step $1$. We show that every element $x\in \SH_{M}(L_{a},\Lambda^{0}_{\K})$ has valuation bigger than $-D$. It follows from the quantum cohomology isomorphism property $\SH_{M}(M,\Lambda^{0}_{\K}) = \H^{*}(M,\K)\otimes_{\K}\Lambda^{>0}_{\K}$ discussed in \S\ref{rel_symp_cohom} (which preserves the valuations) that every non-zero element of $\SH_{M}(M,\Lambda^{0}_{\K})$ has positive valuation. Let $x\in \SH_{M}(L_{a}, \Lambda^{0}_{\K})$ be any element. By \eqref{eq:uniform_torsion} we know that $(0,T^{D}x)\in \ker(\rho)$ and hence there exists a class $y\in \SH_{M}(M,\Lambda^{0}_{\K})$ with
$$r_{K_{b}}(y) = 0 \text{ and } r_{L_{a}}(y) = T^{D}x,$$
where $r = (r_{K_{b}}, r_{L_{a}})$. Let $\iota: \SH_{M}(K,\Lambda^{0}_{\K})\rightarrow \SH_{M}(K,\Lambda_{\K})$ be the standard map induced by inclusion of the coefficients ring and observe that
$$\iota(y) = r^{-1}(T^{D}\iota(x))$$
where $r^{-1}$ is the inverse of \eqref{eq:rest_iso}. Therefore,
$$\nu(\iota(x)) \geq \nu(T^{-D}\iota(y)) = \nu(\iota(y)) - D>-D.$$
Step $2.$ We show that for every Hamiltonian $G:M\times \R/\Z\rightarrow \R$ with $G|_{L_{a}\times \R/\Z}<0$ and every $\alpha\in \QH(M,\Lambda_{\K})\cong\SH_{M}(M,\Lambda_{\K})$ one has 
$$c(\alpha, G) \leq \nu(\alpha) + D.$$
To see this, let $x\in \CF(G, J;\Lambda_{\K})$ be a cycle that represents $\pss_{G}(\alpha)$ and let $d = \nu(x)$. Then $T^{-d}x\in \CF(G,J;\Lambda^{0}_{\K})$. This defines the class $[T^{-d}x] = T^{-d}r(\alpha)$, in $\SH_{M}(L_{a}, \Lambda^{0}_{\K})$. It follows from Step $1$ that 
$$\begin{aligned}
&\nu(T^{-\nu(x)}r(\alpha))>-D; \forall x\in \CF(G,J,\Lambda_{\K}), [x]=\pss_{G}(\alpha),\\
\end{aligned}$$
which implies $c(\alpha, G)\leq \nu(\alpha) +D$. By continuity of spectral invariants one can show the same inequality for all Hamiltonians that vanish on $L_{a}$.

Step $3$. We now prove that for every $F:M\times \R/\Z\rightarrow \R$ that is compactly supported inside $K_{a}\times \R/\Z$ we have $c(1, F)\geq -D$.

By Step $2$ we know that for $\bar{F}$ and every class $0\neq \alpha \in \QH(M,\Lambda_{\K})$ one has 
$$c(\alpha, \bar{F}) \leq \nu(\alpha) + D.$$
Therefore, it follows from the Poincaré duality that
$$\begin{aligned}
c(1, F) &= -\sup\{c(\alpha, \bar{F}) : \pi\circ\Pi(1,\alpha)\neq 0\}\\
&\geq -\sup\{\nu(\alpha) + D : \pi \circ\Pi(1,\alpha)\neq 0\}\\
&\geq -D,
\end{aligned}$$
where the first inequality uses Step $2$ and the second inequality uses the fact that if $\pi \circ \Pi(\alpha, 1)\neq 0$ then $\nu(\alpha) \leq 0$; see \S\ref{sec:spectral_invariants}.
\end{proof}

The following Corollary was shown in \cite[Theorem 1.2]{Ahn2025Comparison} for symplectically aspherical manifolds $(M,\omega)$ and index bounded Liouville domains $K\subset M$. Here we require no conditions on neither $M$ nor $K$. See also \cite[Proposition 6]{MR3548467} for a complete geometric characterization of heavy-ness of compact sets on surfaces of positive genus.

\begin{corollary}\label{cor:the_inequality}
For every compact set $K\subset M$ with $\SH_{M}(K,\Lambda_{\K}) = 0$:
$$c(K)\geq -D_{K},$$
where $D_{K}$ is the infimum of numbers $D\geq 0$ for which $T^{D}\SH_{M}(K,\Lambda^{0}_{\K})= 0$.
\end{corollary}
\begin{proof}
Fix $D > D_{K}$. By the results of \S\ref{sec:cont_nov_tor} we know that $D_{b}\to D_{K}$ as $b \to 0$. Let $b$ be sufficiently small so that $D_{b} < D$. Choose $0 < a < b$ and since $K_{a,b}\subset K_{b}$ we must have $D_{a,b}\leq D_{b} < D$. It follows that
$$T^{D}\SH_{M}(K_{a,b}, \Lambda^{0}_{\K}) =0.$$
Therefore, by Step $3$ of the proof of Theorem \ref{thm:shzero_fin_cap} for every $F\in C_{c}^{\infty}(K_{a}\times \R/\Z)$ we have $c(1,F)\geq -D_{a,b} \geq -D$. Since $K_{a}$ is an open neighborhood of $K$ it follows that 
$$c(K) \geq c(K_{a}) \geq -D_{a,b}\geq -D.$$
Hence, taking $D \to D_{K}$ we obtain the desire result.
\end{proof}
It was proved in \cite[Theorem 1.7(C)]{mak-sun-umut-24} that super-heavy compact sets $K\subset M$ are SH-full i.e.\@, 
\[ \SH_{M}(L;\Lambda_{\K}) =0 \text{ for any compact set } L \subset M \setminus K; \]
see \cite[Theorem 1.13]{mak-sun-umut-24} for a partial converse. Our main theorem implies the full converse:
\begin{corollary}\label{cor:super_heavy}
	Let $K \subset M$ be a compact set. Then $K$ is SH-full if and only if $K$ is super-heavy.
\end{corollary}
\begin{proof}
	Let $K$ be SH-full. To show that $K$ is super-heavy, by Lemma \ref{lem:heav_supheavy_eq} it suffices to show that $\mu(F)=0$ for any non-positive autonomous Hamiltonian $F \in C^\infty(M)$ with $F|_K = 0$. Since $K$ is SH-full, for any $F$ with $\mathrm{Supp} (F) \subset M \setminus K$, we have $\SH_M(\mathrm{Supp}(F);\Lambda_{\K}) = 0$. By Theorem \ref{thm:finite_cap_zero_sh}, this implies that $c(\mathrm{Supp}(F)) < \infty$. It follows that $\mu(F) = 0$. Any non-positive autonomous $F \in C^\infty(M)$ with $F|_{K}\equiv 0$ is a $C^0$-limit of autonomous Hamiltonians with support in $M \setminus K$, so by $C^0$-continuity of $\mu$ we conclude that $\mu(F) = 0$. The converse is proved in \cite[Theorem 1.7(C)]{mak-sun-umut-24}, hence, the proof is complete.	
\end{proof}

It is well-known \cite{varolgunes-rel-symp-hom-21} that if $K$ is displaceable then $\SH_{M}(K,\Lambda_{\K}) = 0$ and
$$D_{K} \leq e(K),$$
where $e(K)$ is the displacement energy of $K$; see also \cite[Theorem 1.11]{disckstein-ganor-26} for a sharper bound in terms of stable displacement energy. So, for a displaceable compact set $K$ we have,
$$-c(K)\leq D_{K}\leq e(K).$$
This immediately recovers and extends a result of Seyfaddini \cite{MR3395260}: for $H$ supported in a disjoint union of displaceable open sets $U_{1}\sqcup \dots \sqcup U_{N}$,
$$c(H)\geq -\max_{1\leq i\leq N} e(U_{i}).$$
This follows from $c(H) \geq c(\sqcup U_{i}) \geq -D_{\sqcup U_{i}}$ and it is obvious from the definition of $D_{\sqcup U_{i}}$ that 
$$-D_{\sqcup U_{i}} = -\max_{1\leq i\leq N} D_{U_{i}}.$$
Moreover, if $(M,\omega)$ is monotone with monotonicity constant $\lambda <0$, or $c_{1}(TM,\omega) = 0$, or $M = \C P^{n}$ we have
$$w_{G}(K)\leq -c(K)\leq D_{K}\leq e(K);$$
$w_{G}(K)$ is the Gromov width of $K$; see Theorem \ref{thm:neg_mon_bdd_cap} and Corollary \ref{cor:proj_space_large_balls}. 
\subsection{Continuity of Novikov torsion}\phantomsection\label{sec:cont_nov_tor}
Recall from the stability property explained in \S\ref{sec:stability} that if $\SH_{M}(K,\Lambda_{\K}) = 0$ then for every small enough compact neighborhood $V$ of $K$ we have $\SH_{M}(V,\Lambda_{\K}) = 0$ as well. Let $K_{a}$ be neighborhoods introduced above for every $a\in \R_{\geq 0}$. For every $a\in \R_{\geq 0}$ define
$$D_{a}:= \inf\{D\geq 0 : T^{D}\SH_{M}(K_{a}, \Lambda^{0}_{\K}) = 0\}.$$
In the following lemma we see $1\otimes T^{s}\in \H^{*}(M,\K)\otimes \Lambda_{\K}^{>0}$ as an element of $\SH_{M}(M,\Lambda_{\K}^{0})$ via the canonical isomorphism $\SH_{M}(M,\Lambda_{\K}^{0}) = \H^{*}(M,\K)\otimes \Lambda_{\K}^{>0}$ explained in \S\ref{sec:quant_cohom_iso}.
\begin{lemma}\label{lem:torsion_vs_almost_units}
For every compact set $K$ in any closed symplectic manifold $M$, the invariant $D_{K}$ is equal to the smallest number $d\in \R$ so that $r_{K}(1\otimes T^{d}) = 0$ inside $\SH_{M}(K,\Lambda_{\K}^{0})$.
\end{lemma}
\begin{proof}
We prove that the raised unit satisfies the following for every $s >0$:
\begin{equation}\label{eq:ind}
1_{K,s} = Sh_{s}(r_{K}(1 \otimes T^{s})),
\end{equation}
where $Sh_{s}$ is the shift map explained in \S\ref{sec:unital_alg}. If $r_{K}(1\otimes T^{s}) = 0$ then the equation above implies that $1_{K,s} = 0$. Therefore, for every $x\in \SH_{M}(K,\Lambda_{\K}^{0})$ we will have
\begin{equation}\label{eq:ind1}
T^{s}Sh_{2s}(x) = C_{s,2s}^{K} \circ Sh_{s}(x) = 1_{K,s} *_s Sh_{s}(x)=0.
\end{equation}
Since $Sh_{s}$ is an $\Lambda_{\K}^{0}$-module isomorphism we must have $T^{s}\SH_{M}(K,\Lambda_{\K}^{0}) = 0$. This implies that $D_{K}$ is smaller than the infimum of real numbers $d$ for which $r_{K}(1 \otimes T^{d}) = 0$. To prove the reverse inequality, suppose that $s > D_{K}$ which implies $T^{s - \eps}\SH_{M}(K,\Lambda^{0}_{\K}) = 0$ for some small enough $\eps > 0$. Therefore,
$$r_{K}(1\otimes T^{s}) = T^{s -\eps}r_{K}(1 \otimes T^{\eps}) = 0.$$
It remains to show the equation \eqref{eq:ind}. We first prove it for $K = M$, i.e., $Sh_{s}(1\otimes T^{s}) = 1_{M,s}$. Since both $\SH_{M}(M,\Lambda_{\K}^{0})$ and the raised relative symplectic cohomologies $\SH_{M}(M,s, \Lambda_{\K}^{0})$ are torsion free, it is enough to prove \eqref{eq:ind} after tensoring with $\Lambda_{\K}$. We have,
$$1_{M,s} = C_{0,s}^{K}(1_{M}) = T^{s}Sh_{s}(1_{M}) = Sh_{s}(1 \otimes T^{s}),$$
where in the last equality we have used $\Lambda^{0}_{\K}$-linearity of $Sh_{s}$ and the fact that $1_{M}:=C_{0,s}^{-1}(1_{M,s})$ is equal to the $\pss$-unit $1\otimes 1$ inside $\H^{*}(M,\K)\otimes \Lambda_{\K} = \SH_{M}(M,\Lambda_{\K})$, see \S\ref{sec:pas_iso}. The Equation \eqref{eq:ind} for any compact subset $K$ now follows from compatibility of the raised units and shift maps with the restriction maps.
\end{proof}
In this section we show the following continuity property:

\begin{theorem}\phantomsection\label{thm:cont_nov_tors}
For every compact subset $K\subset M$ with $\SH_{M}(K, \Lambda_{\K}) = 0:$
$$D_{0} = \lim_{a\to 0}D_{a}.$$
\end{theorem}
\begin{proof}
For every $a\in \R_{\geq 0}$ define $e_{a}(s)\in \SH_{M}(K_{a}, \Lambda^{0}_{\K})$ to be the restriction of class $1 \otimes T^{s}\in \H^{*}(M, \K)\otimes \Lambda^{>0}_{\K}= \SH_{M}(M,\Lambda^{0}_{\K})$, cf.\@ \cite[\S2.3]{MR4808384}.  It is proved in Lemma \ref{lem:torsion_vs_almost_units} that
\begin{equation}\label{eq:the_equality}
D_{a} = \inf\{ d: e_{a}(d) = 0\};
\end{equation}
an alternative way of proving (\ref{eq:the_equality}) is to use that the classes $e_{a}(s)$ satisfy
\begin{equation}\phantomsection\label{eq:semi_units}
e_{a}(s)*_{0}x = T^{s}x \text{ and } e_{a}(s+t)*_{0}x = T^{t}e_{a}(s)*_{0}x,
\end{equation}
where the product $*_{0}$ used here is defined on $\SH_{M}(K, \Lambda^{0}_{\K})$ constructed in \cite[\S4.10]{MR4808384}; see also \cite[Remark 5.16]{Tonkonog-Varolgunes-23}. Detailed proofs of equations in \eqref{eq:semi_units} along with a proof of monotonicity of the Novikov torsion as a symplectic capacity appear in \cite{DGF}, see also \cite[Proposition 2.8]{symplectophagy}. Indeed,
if $d > D_{a}$ then $e_{a}(d) = T^{d - \eps}e_{a}(\eps) = 0,$ for any small $\eps > 0$ with $d-\eps > D_{a}$. 

This implies that $D_{a}\leq D_{b}$ for every $0\leq a \leq b$ since the restriction of the class $e_{b}(d)$ to $\SH_{M}(K_{a},\Lambda^{0}_{\K})$ is equal to $e_{a}(d)$; $K_{a}$ is defined in \eqref{eq:def_of_Ka}. Therefore the limit $\lim_{a\to 0}D_{a}$ exists, we need to show that it is equal to $D_{0}$. Let $d > D_{0}$ be arbitrary. The following claim finishes the proof:

Claim. For every sufficiently small $b>0$ we have $D_{b}\leq d$.

Proof of Claim. By the above discussion $e_{0}(d) = 0$. Let $\{H_{i}\}_{i\geq 1}$ be an acceleration data defining $\SH_{M}(K,\Lambda_{\K})$ with $H_{1}:M\times \R/\Z\rightarrow \R$ a negative $C^{0}$-small Hamiltonian so that 
$$c(1,H_{1})> -d.$$
This implies that there is a cycle $\xi\in \CF(H_{1}, j; \Lambda_{\K})$ representing $\pss_{H_{1}}(1)$ and $\nu(\xi)>-d$ and hence the cycle $z= T^{d}\xi\in \CF(H_{1},J;\Lambda^{0}_{\K})$ and its image under the continuation maps represents the class $e_{0}(d)\in \SH_{M}(K, \Lambda^{0}_{\K})$; recall that the latter is the restriction of $1\otimes T^{d}\in \SH_{M}(M,\Lambda^{0}_{\K})$. Given that $e_{0}(d)\in \SH_{M}(K,\Lambda_{\K}^{0})$ vanishes by the choice of $d > D_{0}$, there must exists an integral chain $y\in \hat{\mathrm{tel}}$, so that 
$$\delta(y) = z.$$
Let $y_{tr}$ be a chain consist of the finitely many of the first terms of $y$, a truncated chain of $y$, so that
$$\nu(y - y_{tr}) >D_{b_{0}}$$
for an apriori fixed number $b_{0}>0$. Applying $\delta$ to $y- y_{tr}$ and observing that $\delta$ only increases the valuations we obtain
$$\delta(y - y_{tr}) = z - \delta (y_{tr}) = T^{D}w,$$
for a chain $w\in \hat{\mathrm{tel}}$ with $\nu(w)=0$ and some constant $D>D_{b_{0}}$. It follows from the definition of $\delta$ that $w$ has finitely many terms which lie in the Floer complexes $\CF(H_{i},J_{i}; \Lambda^{0}_{\K})$ for $1\leq i\leq N$ for some large integer $N$. Consider the family $\{H_{i}\}_{i=1}^{N}$ and observe that for all small enough $b$ one has $H_{i}|_{K_{b}\times \R/\Z}<0$ for all $1\leq i\leq N$. Therefore, we can extend $\{H_{i}\}_{i=1}^{N}$ to an acceleration data, by abuse of notation denoted by $\{H_{i}\}_{i=1}^{\infty}$, for $K_{b}$ for all small enough $b$, and see $[w]\in \SH_{M}(K_{b}, \Lambda^{0}_{\K})$. Therefore, for all small enough $b>0$ the class $e_{b}(d)$ will be the restriction of $[z]$, however, we have,
$$[z] = [T^{D}w] = T^{D}[w] = 0,$$
where the last equality uses the fact that $D>D_{b_{0}}\geq D_{b}$ and the definition of $D_{b}$, i.e., $T^{D_{b}+\eps}\SH_{M}(K_{b}, \Lambda^{0}_{\K}) = 0$ for every $\eps >0$. Hence, $e_{b}(d) =[z] = 0$ which implies $D_{b}\leq d$ and this finishes the proof of the claim.
\end{proof}
Similarly, define $e_{a,b}(s)$ for $0<a<b<\infty$ and $e_{a,\infty}(s)$ for $b<\infty$ be the restriction of the class $1\otimes T^{s}\in \SH_{M}(M,\Lambda^{0}_{\K})$ to the groups $\SH_{M}(K_{a,b}, \Lambda^{0}_{\K})$ and $\SH_{M}(L_{a}, \Lambda^{0}_{\K})$ respectively where recall that $K_{a,b} =K_{b}\backslash\mathrm{int}(K_{a})$ and $L_{a} = M\backslash \mathrm{int}(K_{a})$. Similarly define
\begin{enumerate}
\item $D_{a,b} := \inf\{D\geq 0 : T^{D}\SH_{M}(K_{a,b}, \Lambda^{0}_{\K}) = 0\}.$
\item $D_{a,\infty} := \inf\{D\geq 0 : T^{D}\SH_{M}(L_{a}, \Lambda^{0}_{\K}) = 0\}.$
\end{enumerate}

\begin{lemma}\phantomsection\label{lem:nov_tor_shell}
$D_{a,b} = D_{b}$ for every small enough $0<a<b<\infty$.
\end{lemma}
\begin{proof}
Since $K_{a,b}\subset K_{b}$ it immediately follows that $D_{a,b}\leq D_{b}$ because $e_{a,b}(s)$ is the restriction of $e_{b}(s)$. We now show that the restriction map
\begin{equation}\phantomsection\label{eq:inj_res}
r: \SH_{M}(K_{b}, \Lambda^{0}_{\K})\rightarrow \SH_{M}(K_{a,b}, \Lambda^{0}_{\K}),
\end{equation}
is injective in which case it will follow that $D_{b}\leq D_{a,b}$ and this finishes the proof. To show this, we use the Mayer-Vietoris sequence,
$$\overset{\delta}\longrightarrow\SH_{M}(M,\Lambda^{0}_{\K})\overset{r}\longrightarrow \SH_{M}(K_{b},\Lambda^{0}_{\K}) \oplus \SH_{M}(L_{a}, \Lambda^{0}_{\K})\overset{\rho}\longrightarrow \SH_{M}(K_{a,b},\Lambda^{0}_{\K})\overset{\delta}\longrightarrow,$$
which implies that after localization 
$$r_{L_{a}}:\SH_{M}(M,\Lambda_{\K}) \rightarrow \SH_{M}(L_{a},\Lambda_{\K})$$
is an isomorphism. Since $\SH_{M}(M,\Lambda^{0}_{\K}) =\H^{*}(M,\K)\otimes \Lambda^{>0}_{\K}$ is torsion-free, we must have that the restriction map
$$r_{L_{a}}:\SH_{M}(M,\Lambda^{0}_{\K}) \rightarrow \SH_{M}(L_{a},\Lambda^{0}_{\K})$$
is injective. Suppose now that some element $x\in \SH_{M}(K_{b},\Lambda^{0}_{\K})$ is mapped to zero in $\SH_{M}(K_{a,b},\Lambda^{0}_{\K})$ by the restriction map. Then, by exactness of the above sequence there is an element $y\in \SH_{M}(M,\Lambda^{0}_{\K})$ with
$$r(y) = (x,0),$$
which means $r_{K_{b}}(y) = x$ and $r_{L_{a}}(y)=0$. The latter implies that $y = 0$ and so $x = 0$. This finishes the proof of injectivity if \eqref{eq:inj_res}.
\end{proof}

\subsection{Application to Polterovich's Poisson bracket conjecture}
In this section we prove Corollary \ref{cor:pb_bound}. Let us recall the setting: we say that an open cover $\mathcal U = \{U_{i}\}_{i=1}^{N}$ of a closed symplectic manifold $(M,\omega)$ is $(L,m)$-regular for a subset $L \subset M$ and integer $m \geq 0$, if 
\[ \# \{ i \in I \, | \, x \in U_i\} \leq m+1\]
for all $x \in L$. Also, recall that the Poisson bracket invariant of the cover $\mathcal U$ is defined by 
\[ pb(\mathcal U) = \inf_{\{f_i\}} \max_{x,y \in [-1,1]^N} \norm{\left\{\sum_i x_i f_i, \sum_i y_i f_i\right\}}_{\infty},\]
where the infimum is taken over all partitions of unity $\{f_i\}_{i=1}^{N}$ subordinate to the cover $\mathcal U$. The aim of this section is to prove the following where $e(\mathcal U) = \max_{1\leq i\leq N} e(U_{i})$ and $e(U_{i})$ is the displacement energy of $U_{i}$:
\begin{prop}\phantomsection\label{prop:pb_bound}
	Suppose that $L \subset M$ be a heavy subset, and $m \geq 0$ be an integer. Then for any $(L,m)$-regular cover $\mathcal U = \{U_{i}\}_{i=1}^{N}$ of $M$ by displaceable open sets,
	\begin{equation}\phantomsection\label{eq:the_pb_ineq_heavy}
    pb(\mathcal U) \geq \frac{1}{2m^2(m+1)^2e(\mathcal U)}.
    \end{equation}
\end{prop}
\begin{remark}\phantomsection\label{rem:cor_pb}
When $M$ is monotone and $L=M$ our result recovers
\begin{enumerate}
	\item \cite[Theorem 9]{MR3395260} by Seyfaddini, when $\mathcal U$ is an open cover by Darboux balls satisfying $e(\mathcal U) \leq |\lambda|/2$, where $\lambda$ is the monotonicity constant of $M$, 
	\item \cite[Proposition 5.1]{MR3545016} by Ishikawa, when $\mathcal U$ consists of symplectic embeddings of strictly convex subsets of $\R^{2n}$,
	\item \cite[Corollary 1.10]{MR4583958} by Tanny, $\mathcal U$ consists of domains with incompressible dynamically convex boundaries, such that if $\lambda >0$, $c(U_i) < \lambda$, and for each $i$, either $e(U_i) < \lambda$ or $U$ is a portable Liouville domain, see \cite[Definition 1.5]{MR4583958} for the definition of portability,
	\item \cite[Example 1.9]{MR4844096} by Buhovsky--Tanny, when $M$ is at most of dimension $6$ and $\mathcal U$ consists of symplectic embeddings of Darboux balls $B(r_i)$ which extend to embeddings of balls $B(r_i/\kappa)$ for a certain constant $\kappa$, see \cite[Example 1.6]{MR4844096}.
\end{enumerate}
\end{remark}
We will need the following Lemma from \cite{MR3183407}. Let us start by introducing the required notation: Recall that for any $H \in C^\infty(M)$, we have
\[ \mu(H) = \lim_{k \to \infty}\frac{c(kH)}{k}.\]
For any $G,H \in C^\infty(M)$, we define 
\[ S(G,H) = \sup_s \min\{ \gamma(sG), \gamma(sH)\},\]
were $\gamma(F) = -c(F) - c(\bar F)$. The following is proved in \cite[Proposition 5.2]{MR3183407}:
\begin{lemma}\phantomsection\label{lem:pb}
    For $F,G \in C^\infty(M)$,
    \[ \left |-\mu(F+G) + \mu(F) + \mu(G) \right| \leq \sqrt{2 S(F,G) \norm {\{F,G\}}_\infty}.\]
\end{lemma}
\begin{proof}[Proof of Corollary \ref{cor:pb_bound}/Proposition \ref{prop:pb_bound}]
	As mentioned previously, this is an adaptation of the arguments from \cite{MR3183407}. First suppose that $L$ is superheavy, i.e.,
    $$\mu(F) \geq \inf_{L}F,$$
    for every $F\in C^{\infty}(M)$. Let $\{f_i\}$ be a partition of unity subordinate to the cover $\mathcal U$. Define piecewise smooth functions $F_i$ such that for any $x \in M$, the multi-set $\{F_i(x)\}$ is obtained by reordering the multi-set $\{f_i(x)\}$ in such a manner that 
	\[ F_1(x) \geq F_2(x) \geq \dots \geq F_{N}(x).\]
	Fix $\delta >0$ small enough. Consider the function $F_k - F_{k+1}$. The subset $\{F_k - F_{k+1} \geq \delta\}$ is a disjoint union of compact sets $K^{\delta}_{k,J}$, each of which is contained in some $U_i$; here $J$ is any subset of $\{1,\dots, N\}$ with $k$ elements. Indeed for every subset $J\subset \{1,\dots, N\}$ with $k$ elements let,
    $$K_{k,J}^{\delta} := \{x\in M : \min_{j\in J}f_{j}(x) \geq \max_{i\not\in J}f_{i}(x) + \delta\}.$$
    Then one has the following equality
    $$\{F_{k}-F_{k+1}\geq \delta\} = \sqcup_{\substack{\abs{J}=k}}K_{k,J}^{\delta}.$$
    Moreover, if $x\in K_{k,J}^{\delta}$ then $f_{j}(x)\geq \delta$ for every $j\in J$ which implies
    $$K_{k,J}^{\delta}\subset \cap_{j\in J}U_{j}.$$
    By Corollary \ref{cor:disjoint_union}, it follows that for any smooth function $F$ supported inside $\bigsqcup_{\abs{J}=k} K_{k,J}^{\delta}$, 
	\[ -c(F) \leq \max_{J} D_{K_{k,J}^{\delta}} \leq \max_{1\leq j\leq N} D_{U_j} \leq e(\mathcal U).\]
	In particular,
	\[ \mu(F) = 0 \quad \text{and} \quad S(F, -) \leq e(\mathcal U).\]
	Now pick a non-negative function $\varphi_{k,\delta}$ supported inside $\bigsqcup_{J} K_{k,J}^{\delta}$ such that 
    \[ \norm{(F_k-F_{k+1}) - \varphi_{k,\delta}}_\infty \leq \delta\]
    on $M$. Note that
    \[ \mu(\varphi_{k,\delta}) = 0 \quad \text{and} \quad \gamma(s\varphi_{k,\delta}) \leq e(\mathcal U) \text{ for any s}, \]
    Using the continuity of spectral invariants with respect to the $C^0$-norm, it follows that 
    \[ \mu(F_{k+1}-F_k) \leq \delta \quad \text{and} \quad \gamma(s(F_k-F_{k+1})) \leq e(\mathcal U)+ s \delta\text{ for any s}. \]
    Letting $\delta \to 0$, we get
    \[ \mu(F_k-F_{k+1}) =0 \quad \text{and} \quad S(F_k-F_{k+1},-) \leq e(\mathcal U).\]
	Similar properties hold for the differences $G_{k} - G_{k+1}$ where
    $$G_{k}:= F_{k} - F_{m+2}.$$
    Using Lemma \ref{lem:pb} for the partition of unity $\{F_i\}$, the fact that $||G_{k}, G_{k+1}||_{\infty}\leq pb(\{F_{i}\})$ and $G_{k}- G_{k+1} = F_{k} - F_{k+1}$, we have
	\begin{equation}\phantomsection\label{eq:cor_ob1}
		\mu(G_k) - \mu(G_{k+1}) \leq \sqrt{2e(\mathcal U) pb(\{F_i\})};
	\end{equation}
    note that the functions $G_{k}$ are not smooth everywhere and so one cannot directly use Lemma \ref{lem:pb} for $G_{k}$ but rather one has to work with uniform smooth approximations of these functions. 
    
	Now, since $\#\{ i \in I \, | \, x \in U_i\} \leq m+1$ for every $x \in L$, and $F_1 = \max_{1\leq i\leq N} f_i$ for the partition of unit $\{f_i\}_{i=1}^{N}$ sub-ordinate to $\mathcal U$, it follows that $\inf_{L}G_{1} = \inf_L F_1 \geq 1/(m+1)$; the equality is because at most $m+1$ functions from $\{f_{i}\}_{i=1}^{N}$ are non-zero on $L$ and hence $F_{m+2}$ vanishes on $L$. Since $L$ is superheavy,
	\begin{equation}\phantomsection\label{eq:cor_ob2}
		 \mu(G_1) \geq \inf_L G_1 \geq \frac{1}{m+1}.
	\end{equation}
	Adding up Equations \eqref{eq:cor_ob1} for $i\in \{1,\dots, m\}$ and using \eqref{eq:cor_ob2}, we have
	\[ \frac{1}{m+1} \leq \mu(G_1) \leq \mu(G_{m+1}) + m\sqrt{2e(\mathcal U) pb(\{F_i\})}.\]
    The proof is finished by the definition of $pb(\mathcal{U})$ and the fact that $G_{m+1} = F_{m+1} - F_{m+2}$ which implies $\mu(G_{m+1}) =0$. In the case $L$ is a heavy set, instead of $\mu$ one can work with 
    $$\zeta(F):= -\mu(-F).$$
    For every $F\in C^{\infty}(M)$, applying heavy-ness of $L$ to $-F$, one obtains 
    $$\zeta(F) \geq \inf_{L} F.$$
    Since Lemma \ref{lem:pb} holds also for $\zeta$ the proof above goes through and one proves inequality \eqref{eq:the_pb_ineq_heavy} whenever $L$ is a heavy set.
 \end{proof}
\subsection{Small balls in monotone symplectic manifolds}\phantomsection\label{sec:balls} In this section we study the relative symplectic cohomology of symplectic balls in monotone symplectic manifolds. The following is proved in \cite[Proposition 4.5]{MR3545016}.
\begin{theorem}\phantomsection\label{thm:neg_mon_bdd_cap}
Let $(M,\omega)$ be a symplectic manifold of dimension $2n$ that is either Calabi-Yau, $c_{1} = 0$, or monotone with monotonicity constant $\lambda < 0$. Suppose $\bar{B}(r_{*})\subset M$ is a closed symplectic ball with any radius $r_{*}>0$. If $\lambda > 0$, moreover assume that $\pi r_{*}^{2}< \lambda n$. Then $c(B(r_{*}))= -\pi r_{*}^{2}$.
\end{theorem}

\begin{remark}\phantomsection\label{rem:aspherical_case}
Let $B\subset M$ be a symplectic ball inside any closed symplectic manifold $(M,\omega)$. Suppose the spectral invariants of Hamiltonian functions supported in $B$ are local, i.e., for every $H \in C_{c}^{\infty}(B\times \R/\Z)$ it holds
$$c_{M}(1, H) = c_{\C^{n}}(\min, H),$$
where the left hand side is the spectral invariant of $H$ computed inside $M$ and right hand side is the spectral invariant computed inside the Liouville completion $\C^{n}$ of the ball $B$, and $\min\in \H^{*}(B)$ is the class of the minimum of a perfect Morse function on $B$. Then, by displacement energy bound of $B$ in $\C^{n}$ we immediately get that $c(B) >- \infty$ inside $M$ and hence by Theorem \ref{thm:finite_cap_zero_sh} we have $\SH_{M}(B, \Lambda_{\K}) = 0$. For a locality property with $\F_{2}$-coefficients in symplectically aspherical manifolds and for all symplectic balls see \cite{MR4587314}. It is shown in \cite{alizadeh-shelukhin-locality-26} that for the standard open toric ball $B(r)\subset \C P^{n}$ of radius $r$ the locality holds if $\pi r^{2} \leq  1/2$. Interestingly enough, the spectral capacity of such balls is finite if $\pi r^{2} \leq \frac{n}{n+1}$ which is weaker than $\pi r^{2} \leq 1/2$ for $n>1$; see Remark \ref{rem:entov_pol_toric_balls}.
\end{remark}

\begin{corollary}\phantomsection\label{cor:low_cap_implies_sh_zero}
Let $\bar{B}(r_{*})$ be a closed symplectic ball of any radius $r_{*}>0$ in a closed symplectic manifold $(M,\omega)$. Suppose that either $c_{1}=0$ or $(M,\omega)$ is monotone with monotonicity constant $\lambda<0$, or $\lambda >0$ and $\pi r_{*}^{2}< \lambda n$. Then $$\SH_{M}(\bar{B}, \Lambda_{\K}) = 0.$$
\end{corollary}
\begin{proof}
This follows from Theorems \ref{thm:finite_cap_zero_sh} and \ref{thm:neg_mon_bdd_cap}.
\end{proof}

\begin{remark}\phantomsection\label{rem:entov_pol_toric_balls}
This is consistent with the result of Entov and Polterovich \cite[Example 1.30]{MR2507748} where they show that a toric ball $B(r) = \mu^{-1}(\Delta_{r}) \subset \C P^{n}$ is not heavy if and only if $\pi r^{2}\leq \frac{n}{n+1}$; here $\Delta_{r} = \pi r^{2}\Delta + w$ where $\Delta = \{(x_{i})_{i=1}^{n} \in \R_{\geq 0}^{n} : \sum_{i=1}^{n} x_{i}\leq 1\}$ and $w = -\frac{1}{n+1}(1,\dots, 1)$. Indeed, whenever $\pi r^{2}\leq \frac{n}{n+1}$ then $B(r)$ is stably displaceable and it follows from \cite[Proposition 6.1]{MR2507748} that $B(r)$ is not heavy. And if $\pi r^{2} > \frac{n}{n+1}$ then $B(r)$ contains the Clifford torus which has non-vanishing Floer cohomology hence $B(r)$ is heavy; see \cite{MR2180810, MR2546618}, \cite[\S 8]{MR2507748} and \cite[Theorem 15]{alizadeh-etal-grass-25}. So, together with the main result of Mak-Sun-Varolgunes \cite{mak-sun-umut-24} one has $\SH_{\C P^{n}}(B(r), \Lambda_{\K}) = 0$ if and only if $\pi r^{2} \leq \frac{n}{n+1}$ where we emphasize that $B(r)$ is a standard toric \emph{open} ball of radius $r$ inside $\C P^{n}$; see also \cite[Theorem 1.6]{MR4747567}. For an explicit computation of $\SH_{\C P^{n}}(B(r), \Lambda_{\K}^{0})$ see \cite{disckstein-ganor-26}. See Theorem \ref{thm:neg_mon_bdd_cap} and Corollary \ref{cor:proj_space_large_balls} which prove the above phenomenon for all symplectic balls in $\C P^{n}$.
\end{remark}

\subsection{Algebraic obstructions for SH-invisible large balls}\phantomsection\label{sec:alg_obst}
In this section we show algebraic obstructions to the existence of large balls, i.e., symplectic balls $B(r)$ of radius $r$ with $\pi r^{2} >\lambda n$, inside monotone symplectic manifolds $(M,\omega)$ with monotonicity constant $\lambda >0$, so that $\SH_{M}(\bar{B}(r), \Lambda_{\K}) = 0$.
\begin{theorem}\phantomsection\label{thm:nilp_obst}
Assume that $B(r)\subset M$ is a symplectic ball with $\pi r^{2}\geq\lambda n$. If $\SH_{M}(\bar{B}(r), \Lambda_{\K}) = 0$ then a quantum class of the form
$$x = \mu + \sum_{r_{i}\neq 0}x_{i}T^{r_{i}}\in \QH^{2n}(M, \Lambda_{\K})$$ 
must be nilpotent, there is an integer $k$ with $x^{k} = 0$, where $x_{i}\in \H^{*}(M,\K)$
\end{theorem}
\begin{proof}
By the stability property of the relative symplectic homology discussed in \S\ref{sec:stability} we can assume that $\pi r^{2} >\lambda n$. Let $\lambda n< s < \pi r^{2}$ be some number and $G:M \rightarrow \R$ be a non-negative radial Hamiltonian compactly supported inside $B(r)$ with $c(1, -G) = -s$. By the Poincaré duality formula for the spectral invariants over the monotone Novikov coefficients $\Lambda_{\omega}$ we have,
$$s = -c(1, -G) = \sup\{c(x,G) : \pi \circ \Pi(1, x) \neq 0\};$$
the supremum can be taken to be over $x\in \QH^{2n}(M,\Lambda_{\omega})$. This implies that there exists a quantum cohomology class $x\in \QH^{2n}(M,\Lambda_{\omega})$ with $c_{\Lambda_{\omega}}(x,G)>\lambda n$; since $c_{\Lambda_{\omega}}=c$ where the latter is defined using the universal Novikov field $\Lambda_{\K}$, we also have $c(x,G)>\lambda n$. Since $\pi \circ \Pi(1,x)\neq 0$ we conclude that 
\begin{equation}\phantomsection\label{eq:form}
x = \mu + \sum_{r_{i}\neq 0}x_{i}T^{r_{i}}\in \QH^{2n}(M,\Lambda_{\K})
\end{equation}
for some $x\in \H^{*}(M, \K)$. We claim that $x$ is nilpotent. Suppose it is not, so for every integer $m \geq 1$ we have $x^{m}\neq 0$. Then, it follows from triangle inequality that,
$$c(1,-mG) + mc(x,G)\leq c(x^{m}, 0) = \nu(x^{m}).$$
Notice that $\deg(x^{m}) = 2mn$, so if $yT^{\lambda k}$ appears in $x^{m}$, where $y\in \H^{*}(M,\K)$, we must have $\deg(y) + 2k = 2mn$ and since $\deg(y)\geq 0$ we must have $k\leq mn$ and hence,
$$c(1,-mG) \leq \nu(x^{m}) - mc(x,G)\leq m(\lambda n - c(x,G)),$$
which given that $c(x,G)>\lambda n$ implies that the spectral capacity of $B(r)$ is infinite. Applying Theorem \ref{thm:shzero_fin_cap} we conclude that $\SH_{M}(\bar{B}(r), \Lambda_{\K}) \neq 0$ which is a contradiction.
\end{proof}
The following corollary complements Theorem \ref{thm:neg_mon_bdd_cap} in the case of $\C P^{n}$.
\begin{corollary}\phantomsection\label{cor:proj_space_large_balls}
Let $(\C P^{n},\omega_{FS})$ be the complex projective space normalized so that $\omega_{FS}(\C P^{1}) = 1$. Let $B(r)\subset \C P^{n}$ be any symplectic ball with
$$\pi r^{2} > \frac{n}{n+1}.$$
Then, $\SH_{\C P^{n}}(B(r), \Lambda_{\K})\neq 0$ and $B(r)$ has infinite spectral capacity.
\end{corollary}
\begin{proof}
This follows from Theorem \ref{thm:nilp_obst}, that $\QH^{2n}(\C P^{n}, \Lambda_{\K}) = \K\mu$ and the fact that $\mu$ is not nilpotent.
\end{proof}
See Theorem \ref{thm:large_ball_HPM} for a generalization of the above result.
\begin{remark}
Similar result holds for large balls inside $\mathrm{Gr}(k,N), 2\leq k\leq N-2,$ since the top pure degree quantum cohomology classes of the form \eqref{eq:form} are not nilpotent for these manifolds; this can be checked by direct calculations using the quantum Schubert calculus; see \cite{alizadeh-etal-grass-25}. However, it is known \cite{MR2171798} that the Gromov width of $\mathrm{Gr}(k,N)$ is equal to $\lambda N$, while the half of the dimension is equal to $k(N-k)$. If $\lambda k(N-k)\leq \lambda N$ then one must have $k = 1$ or $k =2, N=4$. Therefore, for $k\geq 3$ and $k=2, N\geq 5$ all symplectic balls $B(r)$ in $\mathrm{Gr}(k,N)$ have symplectic capacity $\pi r^{2}\leq  \lambda N< \lambda k(N-k)$ implying that ``large balls'' do not exists in $\mathrm{Gr}(k,N)$ with $k\geq 3$ or $k=2, N\geq 5$. The case of $\mathrm{Gr}(1,N) = \mathrm{Gr}(N-1, N)$ is studied in Corollary \ref{cor:proj_space_large_balls}. The case $\mathrm{Gr}(2,4)$ also satisfies the nilpotent criterion of Theorem \ref{thm:nilp_obst} and hence every ball of capacity $a> \lambda k(N-k)= \frac{1}{4}2(4-2) = 1$ will be heavy; here a Schubert line has area equal to $1$, see \cite{alizadeh-etal-grass-25}.
\end{remark}

\begin{example}
Consider the standard torus $(T^{4},\omega_{st})$ and a closed symplectic ball $\bar{B}(r)\subset T^{4}$ that is displaceable by a Hamiltonian compactly supported inside a Darboux ball $B(R)$ containing $\bar{B}(r)$. Let $a = \pi r^{2}$. Let $B(\eps)\subset T^{4}\backslash B(R)$ be a symplectic ball of radius $\eps>0$ chosen small enough so that $2\pi \eps^{2}<\pi r^{2}$. Consider the symplectic blow up $T^{4}(\eps)$ of $T^{4}$ at the ball $B(\eps)$ equipped with the symplectic form $\omega_{\eps}$ satisfying
$$[\omega_{\eps}] = \pr^{*}[\omega_{st}] - \pi \eps^{2}e,$$
where $e = \mathrm{PD}(E)$ and $E$ is the exceptional sphere with area $-\pi \eps^{2}e(E)$; the map $\pr: T^{4}(\eps)\rightarrow T^{4}$ is the blow up map. We then have 
$$c_{1}(TT^{4}(\eps)) = \pi^{*}c_{1}(TT^{4}) - e = -e.$$
This implies that $T^{4}(\eps)$ is monotone with monotonicity constant $\lambda =\pi \eps^{2}$. Then, we have a symplectic ball $B(r)\subset T^{4}(\eps)$ with symplectic capacity $\pi r^{2}> \lambda n=2\pi \eps^{2}$ and it is displaceable and hence $\SH_{T^{4}(\eps)}(\bar{B}(r), \Lambda_{\K}) = 0$. The quantum class $\mu = \mathrm{PD}([\mathrm{pt}])\in \QH^{4}(T^{4}(\eps))$ is nilpotent; this is consistent with Theorem \ref{thm:nilp_obst}. To see that $\mu$ is nilpotent, notice that all holomorphic spheres in $T^{4}(\eps)$ are constant except the exceptional divisor $E$: they project to $T^{4}$ and can be lifted to $\C^{4}$. So it is clear from the definition of the quantum product that the quantum contributions to $\mu * \mu$ vanish and classical term $\mu \cup \mu$ is zero by degree reasons.
\end{example}

\section{Large balls and Floer-essential Lagrangians}\phantomsection\label{sec:gromov_width_lag}
\subsection{Twisted Lagrangian quantum cohomology}\phantomsection\label{sec:twist_LQH}
In this section the ground field will be $\K = \C$; we will explain at the end of the proof of Theorem \ref{thm:large_ball_HPM} how to replace $\C$ with $\Q$ coefficients. The Lagrangian submanifolds in this section are assumed to be spin as we will be working with $\C$ coefficients. For a detailed construction of the Lagrangian quantum cohomology we refer the reader to \cite{MR2546618, biran-cornear-lag-quan-hom-09}. We quickly sketch the construction here. Let $L$ be a closed monotone Lagrangian submanifold with minimal Maslov number $N_{L}\geq 2$. The base filed here is $\C$. Let $\RR$ be a (commutative graded) algebra over the following ring where $\deg(T^{A}) = \mu(A)$:
$$\t{\Lambda}^{+}:= \{P(T)\in \C[\H^{D}_{2}(M,L)] : P(T) = a_{0} + \sum_{\beta, \mu(\beta)>0} a_{\beta}T^{\beta}\},$$
where we identify elements of $\C[\H_{2}^{D}(M,L)]$ with polynomials in variable $T$ and coefficients in $\C$. The role of $\RR$ is to give weights to the disks contributing to the pear differential, and usually as part of the data, $\RR$ comes with a unital degree-preserving ring map $q: \t{\Lambda}^{+}\rightarrow \RR$ inducing the algebra structure. 

Pick a Morse function $f:L\rightarrow \R$, a generic metric $\rho$ on $L$ and a generic compatible almost complex structure $J$ on $M$. One considers the complex $\mathrm{PC}(L,f,\rho,J)$ that is a free $\RR$-module generated by the critical points of $f$. The differential is $\RR$-linear and for a critical point $z\in \mathrm{Crit}(f)$ one defines $dy = \sum n(x,y)q(T^{A})x$ where the some is over $x\in \mathrm{Crit}(f)$ and $A\in \pi_{2}(M,L)$ and the coefficient is the signed number of isolated solutions, up to some natural identifications, to the following problem,
\begin{enumerate}
\item $(u_{1}, \dots, u_{k})$ where $u_{j}:\D \rightarrow M$ is a non-constant $J$-holomorphic disk with boundary on $L$.
\item For all $2\leq j\leq k$ one has $u_{j}(-1,0)\in W^{u}(u_{j-1}(1,0))$, $u_{1}(-1,0)\in W^{u}(x)$ and $y\in W^{u}(u_{k}(1,0))$.
\item $[u_{1}] + \dots + [u_{k}] = A.$ For $A = 0$ we define $n(x,y)$ to be the signed count of unparametrized negative gradient trajectories from $x$ to $y$.
\end{enumerate}
The moduli space of such configurations is a compact smooth manifold for generic data $(f,\rho, J)$ with dimension 
$$\abs{x} - \abs{y} + \mu(A) -1.$$ 
The homology of the above complex is denoted by $\QH(L, \RR)$. Let 
$$\rho\in \mathrm{Hom}_{0}(\H_{1}(L,\Z), \C^{*})$$ 
be a complex local system on $L$. Let $\Lambda^{\rho} = \C[t^{-1},t]$ with the algebra structure defined by 
$$q: \t{\Lambda}^{+}\rightarrow \C[t^{-1},t]; T^{A}\mapsto \rho(\partial A)t^{\mu(A)/N_{L}};$$ 
here $\deg(t) = N_{L}$. Then, there is an isomorphism 
$$\QH^{*}(L, \Lambda^{\rho}) = \HF^{*}((L, E_{\rho}), (L, E_{\rho})),$$
where the latter is the Lagrangian Floer cohomology of $L$ deformed by the local system $\rho$; here $E_{\rho} \rightarrow L$ is a complex line bundle whose monodromy. over a loop $\gamma \subset L$ is the multiplication by $\rho([\gamma])$; see \cite{MR2424172, biran-cornear-lag-quan-hom-09, MR2122744, MR3076063}. There is a product structure \cite[\S2.2]{MR2928987} on the quantum cohomology with a unit which we denote by $1_{L}$. We denote the unit of the quantum cohomology $\QH(M,\Lambda^{\rho}) = \H(M,\C)\otimes_{\C} \Lambda^{\rho}$ by $1_{M}$. There is a module action of the latter on the former:
$$\mathrm{m}: \QH(M,\Lambda^{\rho})\otimes \QH(L,\Lambda^{\rho})\rightarrow \QH(L,\Lambda^{\rho}),$$
and it satisfies $\m(1_{M}, 1_{L}) = 1_{L}$. The following combines results from \cite{MR2180810,MR2546618}, \cite[\S8]{MR2507748}, and \cite{MR3850107}. See also \cite[Theorem 15]{alizadeh-etal-grass-25}.
\begin{theorem}\phantomsection\label{theorem:lagrangian_control}
Suppose that $\QH(L, \Lambda^{\rho})\neq 0$, equivalently $1_{L}\neq 0$. Then the following Lagrangian control property holds:
\begin{equation}\phantomsection\label{eq:lagrangian-control}
c(1_{M},H_{t})\le \int_{0}^{1}\max_{L}H_{t}dt.
\end{equation}
\end{theorem}

\subsection{Landau-Ginzburg potential}\phantomsection\label{sec:LG_potential}
Let $(M,\omega)$ be a closed monotone symplectic manifold and $L\subset M$ be a closed monotone Lagrangian submanifold with minimal Maslov number equal $2$, i.e.,
$$\mu(\pi_{2}(M,L)) = 2\Z,$$
and $[\omega]= \kappa \mu$ on $\pi_{2}(M,L)$. Let $j$ be a generic $\omega$-tame almost complex structure on $M$ and let $\beta\in \H_{2}^{D}(M,L)$ be a disk-class with Maslov index $2$. Let $\t{\mathcal{M}}(\beta, j)$ be the space of all $j$-holomorphic disks $u: (\D,\partial \D) \rightarrow (M,L)$ representing $\beta$ and denote by $G = \mathrm{PSL}(2,\R)$ the group of bi-holomorphisms of $\D$. Consider the space of $j$-holomorphic disks with one boundary marked point, i.e.,
$$(\t{\mathcal{M}}(\beta, j) \times \partial\D)/G,$$
which is known to be a compact smooth manifold of dimension $n$; see \cite{MR2546618}. The one marked point defines an evaluation map
$$\mathrm{ev}: (\t{\mathcal{M}}(\beta, j) \times \partial\D)/G \rightarrow L; (u,z)\mapsto u(z).$$
This is a smooth map and the degree of this map $\deg(\ev)$ is denoted by $\nu(\beta)$ and it does not depend on $j$. One can show that there are at most finitely many classes $\beta$ with $\nu(\beta)\neq 0$ and one can define,
$$W_{L}: \mathrm{Hom}_{0}(\H_{1}(L,\Z), \C^{*}) \rightarrow \C; \rho\mapsto \sum_{\substack{\beta\in \H_{2}(M,L)\\ \mu(\beta) = 2}}\nu(\beta)\rho(\partial \beta);$$
where the subscript $0$ means that they are trivial on the torsion subgroup. There is an explicit coordinate expression for the Landau-Ginzburg potential $W_{L}$ defined above. Suppose $\{e_{1}, \dots,e_{k}\}$ is a basis of $\H_{1}(L,\Z)/T = \Z^{k}$. One can identify $\mathrm{Hom}_{0}(\H_{1}(L,\Z), \C^{*}) = (\C^{*})^{k}$ and write,
$$W_{L}: (\C^{*})^{k} \rightarrow \C; (z_{1},\dots, z_{k}) \mapsto \sum_{\substack{\beta\in \H_{2}(M,L)\\ \mu(\beta) = 2}}\nu(\beta)z_{1}^{\partial_{1}\beta}\dots z_{k}^{\partial_{k}\beta},$$
where $\partial \beta = (\partial_{1}\beta) e_{1} + \dots + (\partial_{k}\beta) e_{k}$. The Landau-Ginzburg potential does not depend on the choice of the almost complex structure and only depends on the Hamiltonian isotopy class of $L$. The following result of Biran and Cornea \cite[Proposition 3.3.1]{MR2928987} plays an important role in this section.
\begin{theorem}\phantomsection\label{thm:BC_thm}
Let $\rho = (z_{1},\dots, z_{k})\in (\C^{*})^{k}$. If $\QH(L, \Lambda^{\rho})\neq 0$ then $\rho$ is a critical point of $W_{L}$. Moreover, if $\H^{*}(L,\R)$ is generated by $\H^{1}(L,\R)$, then for every critical point $\rho$ of $W_{L}$ we have $\QH(L,\Lambda^{\rho})\neq 0$.
\end{theorem}

\begin{corollary}\phantomsection\label{cor:non-zero-QH}
If $L = T^{n}$ is a monotone torus with minimal Maslov number $2$ and $\rho \in (\C^{*})^{n}$ is a critical point of its corresponding Landau-Ginzburg potential $W_{L}$, then, $\QH(L,\Lambda^{\rho})\neq 0$.
\end{corollary}

\begin{corollary}
Suppose $L\subset M$ is a monotone Lagrangian torus with minimal Maslov number $2$ and assume that its Landau-Ginzburg potential $W_{L}$ has at least one critical point. Then, $L$ is a heavy set.
\end{corollary}
\begin{proof}
This immediately follows from Corollary \ref{cor:non-zero-QH} and Theorem \ref{theorem:lagrangian_control}.
\end{proof}

\subsection{Lagrangian Flux and relative star shapes}\phantomsection\label{sec:lag_flux}
Let $\{L_{t}\}_{t\in [0,1]}$ be a smooth family of closed Lagrangian submanifolds in $M$. Denote $L = L_{0}$. The Lagrangian flux of $\{L_{t}\}$ is an element of $\H^{1}(L,\R)$ denoted by $\Flux(\{L_{t}\})$ and by Poincaré duality as an element of $\H_{1}(L,\R)\rightarrow \R$ is defined by 
$$\Flux(\{L_{t}\}) (a) = \int_{C_{a}}\omega,$$
where one picks a real cycle $\alpha: \R/\Z\rightarrow L$ representing $a$ and $C_{a}: [0,1] \times \R/\Z\rightarrow M$ is by definition the cylinder swept by the trace of $\alpha$ along the isotopy $\{L_{t}\}$.

A Lagrangian isotopy $\{L_{t}\}_{t\in [0,1]}$ is called a star-isotopy \cite[\S1.1]{MR4822930} if 
$$\Flux(\{L_{t}\}_{t\in [0,t_{0}]}) = t_{0}\Flux(\{L_{t}\}_{t\in [0,1]}); \forall 0\leq t_{0}\leq 1.$$
Define the following star shape of $M$ relative to $L$:
$$\mathrm{Sh}^{*}_{L}(M) := \{\Flux(\{L_{t}\}_{t\in [0,1]}) : \{L_{t}\} \text{ is an star Lag. isot. with $L_{0} =L$}\}.$$
The following is so called the Newton polytope of the Landau-Ginzburg potential $W_{L}$ of $L$:
$$P_{L}:= \mathrm{Conv}\{\partial \beta\in \H_{1}(L,\Z) : \mu(\beta) = 2, \nu(\beta)\neq 0\}\subset \H_{1}(L,\R),$$
where $\nu(\beta)$ is defined in \S\ref{sec:LG_potential} and $\beta \in \H_{2}^{D}(M,L)$. Define,
$$P_{L}^{\vee}:= \{\alpha\in \H^{1}(L,\R) : \langle \alpha, \gamma\rangle >-1, \forall \gamma \in P_{L}\}.$$
The following is proved by Shelukhin, Tonkonog, and Vianna \cite[Corollary 5.7]{MR4822930}:
\begin{theorem}\phantomsection\label{thm:shel_ton_vian}
Let $L\subset M$ be a monotone Lagrangian submanifold with monotonicity constant $c>0$, i.e., $[\omega] = c\mu\in \H^{2}(M,L,\R).$ Then,
$$\Sh^{*}_{L}(M)\subset 2c P_{L}^{\vee}.$$
\end{theorem}

\subsection{A Floer-essential Lagrangian in a large ball}\phantomsection\label{sec:floer_ess_lag_big_ball}
We apply Theorem \ref{thm:shel_ton_vian} to compute the Landau-Ginzburg potential of a Lagrangian torus in a Darboux chart $B(r)\subset M$. To apply Theorem \ref{thm:shel_ton_vian} in this section we assume that $[\omega] = c\mu$ on $\H_{2}(M,L,\Z)$ and $[\omega] = \lambda c_{1}(TM,\omega)$ on $\H_{2}(M, \Z)$; it is not hard to check that $\lambda = 2c$. Let $a = \pi r^{2}$ and suppose that $a > \lambda n$. Let
\begin{equation}\phantomsection\label{eq:mon_torus}
L = \{\pi \abs{z_{i}}^{2} = \lambda; 1\leq i\leq n\}\subset B(r).
\end{equation}
It is not hard to check that $L$ is monotone with monotonicity constant $c = \lambda/2$. Indeed, if $\beta\in \H_{2}(M,L,\Z)$ with 
$$\partial \beta = \sum_{i=1}^{n}m_{i}e_{i},$$
where $e_{i}$ are the standard generators if $\H_{1}(L,\Z)$, let $D_{i}$ be the standard disk with boundary $e_{i}$, find $A\in \H_{2}(M,\Z)$ with 
$$\beta = A + \sum_{i=1}^{n}m_{i}[D_{i}].$$
Each $[D_{i}]$ has area $\lambda$ and Maslov index $2$ and $\mu(A) = 2c_{1}(A)$. So we have,
$$\omega(\beta) - c\mu(\beta) = \omega(A) - \lambda c_{1}(A)=0;$$
the latter is by homological monotonicity of $M$. The goal is to compute the Landau-Ginzburg potential $W_{L}:(\C^{*})^{n}\rightarrow \C$ of $L$. Suppose $Cz_{1}^{m_{1}}z_{2}^{m_{2}}\dots z_{n}^{m_{n}}$ appears in $W_{L}$ with $C = \nu(\beta) \neq 0$ where $\partial\beta = m_{1}e_{1} + \dots+m_{n}e_{n}$. Since $\nu(\beta)\neq 0$ and $\mu(\beta) = 2$ we have that $\partial\beta\in P_{L}$. The symplectic area of each Maslov index $2$ disk with boundary on $L$ is equal to $\lambda = 2c$. Let 
$$\Delta_{a} = \{(u_{1},\dots, u_{n})\in \R^{n}_{>0} : \sum_{i=1}^{n}u_{i}<a\}.$$
For every $u = (u_{1},\dots, u_{n})\in \Delta_{a}$ define $L_{u} = \{\pi \abs{z_{i}}^{2} = u_{i}\}$. Consider the segment from $\lambda \u1 = (\lambda,\dots, \lambda)$ to $u$ and define $L_{t} := L_{\lambda\u1 + t(u - \lambda\u1)}; t\in [0,1]$. The flux of this isotopy satisfies
$$\Flux(\{L_{t}\}_{t\in [0,t_{0}]}) = t_{0}(u - \lambda\u1).$$
Hence, the isotopy is a star Lagrangian isotopy. Therefore, it follows from Theorem \ref{thm:shel_ton_vian} that $u - \lambda\u1\in \lambda P^{\vee}_{L}$ which together with $\partial \beta= m_{1}e_{1}+ \dots + m_{n}e_{n}\in P_{L}$ implies,
$$\lambda + \langle u - \lambda\u1, \partial \beta\rangle>0.$$
Taking $u\to 0$ one obtains $S:= m_{1} + \dots + m_{n}\leq 1$. Taking $u \to ae_{j}$ implies 
\begin{equation}\phantomsection\label{eq:vertex}
\lambda(1 - S) + am_{j}\geq 0
\end{equation}
First suppose that $m_{i}\geq 0$ for all $1\leq i\leq n$. Then, $\partial \beta\in\{0, e_{1}, \dots, e_{n}\}$. Otherwise let $-k = \min_{1\leq i\leq n}m_{i}$ for some $k \geq 1$. Write,
$$S = -kn + h; h \geq 0.$$
Without loss of generality assume that $m_{1} = -k$ and apply inequality \eqref{eq:vertex} for $j =1$ to obtain
$$0\leq \lambda (1-S) - ak = \lambda(1- h) - k(a - \lambda n).$$
Since $a > \lambda n$ we must have $0\leq h <1$ which implies $h = 0$ and hence $m_{i} = -k$ for all $1\leq i\leq n$. Therefore,
\begin{equation}\phantomsection\label{eq:first_comp_potential}
W_{L}(z_{1},\dots, z_{n}) = c_{0} + c_{1}z_{1} + \dots + c_{n}z_{n} + \sum_{1\leq k\leq \lfloor \frac{\lambda}{a - \lambda n}\rfloor}\frac{d_{k}}{(z_{1}\dots z_{n})^{k}}.
\end{equation}

See \cite[\S8.1]{MR2928987} for a similar calculation of the potential in the complex projective space $\C P^{n}$. 

The constant term $c_{0}$ must vanish as shown in \cite[Lemma 3.3]{MR3974686}. One can show that a $J$-holomorphic disk $u: (\D,\partial \D) \rightarrow (M,L)$ with Maslov index $2$ and area equal to $\lambda$ and boundary on a standard generator of $\H_{1}(L,\Z)$ must remain inside $B(r)$, where we choose $J$ so that it is equal to the standard complex structure on a slightly smaller ball inside $B(r)$. To see this, let $\lambda n < b < a = \pi r^{2}$ and suppose that $u(\D)$ leaves $B(r_{b})$ with $\pi r_{b}^{2} = b$. Let $D := u(\D)$ and $\Gamma := D \cap \partial \bar{B}(r_{b})\neq \emptyset$. Then, for the standard primitive $\alpha = -\frac{1}{4}d\abs{z}^{2}\circ j_{st}$ of $\omega$ one has
$$\int_{D\cap \bar{B}(b)}\omega = \int_{\Gamma \sqcup \partial D}\alpha = \int_{\partial D}\alpha + \int_{\Gamma}\alpha = \lambda + \int_{\Gamma}\alpha>\lambda;$$
for the last inequality we used the fact that if $\nu$ is the outward norm vector field along $u^{-1}(\Gamma)\subset\D$ then $(u^{*}\alpha)(j_{st}\nu) = \frac{1}{2}d\abs{u}^{2}(\nu)> 0$.

Therefore, the count of Maslov index $2$ disks with boundary being the standard generators of $\H_{1}(L,\Z)$ inside $M$ is the same as inside the ball $B(r)$; the latter is computed in \cite{MR2282365} and it follows that $c_{i} = 1$ for all $1\leq i\leq n$. So,
$$W_{L}(z_{1},\dots, z_{n}) = z_{1} + \dots +z_{n} + \sum_{1\leq k\leq \lfloor \frac{\lambda}{a - \lambda n}\rfloor}\frac{d_{k}}{(z_{1}\dots z_{n})^{k}}.$$
Tonkonog, in his unpublished work \cite[Theorem 1.1]{tonkonog2018string}, shows that $\mathrm{CT}(W_{L}^{d})$, the constant term of the $d$-th power of the potential $W_{L}$ for the above monotone Lagrangian torus, satisfies,
\begin{equation}\phantomsection\label{eq:const_term}
\mathrm{CT}(W^{d}_{L}) = d! p_{d}(M),
\end{equation}
where $p_{d}(M)$ is the degree $d$ quantum period of $M$:
$$p_{d}(M) = \sum_{\substack{A\in \H_{2}(M,\Z) \\ c_{1}(A) = d}}\int_{[\overline{\mathcal{M}}_{0,1}(M,A)]^{\mathrm{virt}}} \psi_{1}^{d-2} \ev^{*}(\mathrm{PD}[\mathrm{pt}]),$$
where $\overline{\mathcal{M}}_{0,1}(M,A)$ is the moduli space of genus zero stable maps in class $A$ with one marked point, $[\overline{\mathcal{M}}_{0,1}(M,A)]^{\mathrm{virt}}$ is the virtual fundamental cycle of the moduli space, and $\psi_{1}$ is the first Chern class of the complex line bundle $\mathcal{L}\rightarrow \overline{\mathcal{M}}_{0,1}(M,A)$ with fiber $T^{*}_{z}\Sigma$ at the point $(u,z)$ where $u:\Sigma\rightarrow M$ is a genus zero stable map. As a corollary, we have
\begin{theorem}\phantomsection\label{thm:large_ball_HPM}
Suppose $(M,\omega)$ is a closed homologically positive monotone symplectic manifold with monotonicity constant $\lambda>0$, i.e., $[\omega] = \lambda c_{1}$ on $\H_{2}(M,\Z)$. Assume that it has a non-zero quantum period $p_{d}(M)$ for some $d\geq 2$. Then, for every symplectic ball $B(r)$ with $\pi r^{2}>\lambda n$ and the Lagrangian torus $L\subset B(r)$ as in \eqref{eq:mon_torus} one has,
$$\QH(L,\Lambda^{\rho})\neq 0,$$
where $\rho$ is some local system on $L$. Consequently, $\SH_{M}(\bar{B}, \Lambda_{\K})\neq 0$.
\end{theorem}
\begin{proof}
Observe that $p_{d}(M)\neq 0$ implies that one of the constants $d_{k}, 1\leq k \leq \lfloor\frac{\lambda}{a - \lambda n}\rfloor$ must be non-zero by the formula of Tonkonog \eqref{eq:const_term}.

The potential $W_{L}$ has a critical point; this is elementary as one plugs in $z = (t,t,\dots,t)$ and obtains a polynomial in $t$ with non-zero roots.

Let $x\in (\C^{*})^{n}$ be a critical point of $W_{L}$ and let 
$$\rho\in \mathrm{Hom}_{0}(\H_{1}(L,\Z), \C^{*}),$$
be the corresponding local system for $L$ defined by $\rho(e_{i}) =x_{i}$. Then, by Theorem \ref{thm:BC_thm} we have
$$\QH(L, \Lambda^{\rho})\neq 0.$$
It follows from Theorem \ref{theorem:lagrangian_control} that $L$ is a heavy Lagrangian submanifold where spectral invariants are computed with $\C$ coefficients. To get the heavy-ness with $\Q$ coefficients observe that for every Hamiltonian $H$ on $M$, every representative of $\pss_{H}(1_{M})$ with rational coefficient is also a representative of $\pss_{H}(1_{M})$ with complex coefficient, hence
$$c_{\Lambda_{\Q}}(1_{M},H)\leq c_{\Lambda_{\C}}(1_{M},H) \leq \int_{0}^{1}\max_{L} H_{t} dt,$$
which implies heavy-ness with $\Q$ coefficients. So, by \cite[Theorem 1.7]{mak-sun-umut-24} that $\SH_{M}(L,\Lambda_{\K})\neq 0$ and $\SH_{M}(\bar{B}, \Lambda_{\K})\neq 0.$
\end{proof}

\begin{remark}\phantomsection\label{rem:big_ball_in_comp_proj}
Let $M = \C P^{n}$ with monotonicity constant $\lambda = \frac{1}{n+1}$. Suppose $B(r)\subset \C P^{n}$ is a symplectic ball of symplectic capacity $a = \pi r^{2} > \lambda n$ and let $L\subset B(r)$ be the monotone torus as in \eqref{eq:mon_torus}. We know that 
$$W_{L}(z_{1},\dots, z_{n}) = z_{1} + \dots + z_{n} + \sum_{k\geq 1}\frac{d_{k}}{(z_{1}\dots z_{n})^{k}}.$$
Since the right side of Tonkonog's constant term formula \eqref{eq:const_term} is independent of the monotone torus we can indeed compute $\{d_{k}\}_{k\geq 1}$ given that we know the potential function for the Clifford torus $T\subset \C P^{n}$; the corresponding coefficients for $T$ are $d_{1}^{\mathrm{Cl}} = 1$ and $d_{k}^{\mathrm{Cl}} = 0$ for $k\geq 2$. The first time $d_{1}$ appears in the constant term of $W^{r}_{L}$ is for $r = n + 1$ where
$$\mathrm{CT}(W^{n+1}_{L}) = (n+1)! d_{1}.$$
On the other hand $\mathrm{CT}(W^{n+1}_{T}) = (n+1)!$ which implies $d_{1} = 1$. The first time $d_{2}$ appears in the constant term of $W^{r}_{L}$ is for $r = 2n +1$ where
$$\mathrm{CT}(W^{n+1}_{L}) = \frac{(2n+1)!}{(2!)^{n}} d_{2}.$$
While one has $\mathrm{CT}(W^{n+1}_{T}) =0$ and so $d_{2} = 0.$ Inductively, one can show that $d_{k} = 0$ for all $k\geq 2$. Therefore, 
$$W_{L}(z_{1},\dots, z_{n}) = z_{1} + \dots + z_{n} + \frac{1}{z_{1}\dots z_{n}}.$$
So, $\QH(L, \Lambda^{\rho})\neq 0$ for $\rho = (\zeta, \dots, \zeta)$ where $\zeta^{n+1} = 1$; the latter is a critical point of $W_{L}$. And consequently for every ball $B(r)\subset \C P^{n}$ with $\pi r^{2}>\frac{n}{n+1}$ we have $\SH_{\C P^{n}}(\bar{B}(r), \Lambda_{\C}) \neq 0$; this recovers Corollary \ref{cor:proj_space_large_balls}. We remark that the inclusion $\Q\rightarrow \C$ induces a map on the corresponding relative symplectic cohomologies with ground field coefficients $\Q$ and $\C$ and it send the unit $1_{K,\Q}$ to $1_{K,\C}$. Therefore, we also have $\SH_{\C P^{n}}(\bar{B}(r), \Lambda_{\Q})\neq 0$.
\end{remark}

\bibliographystyle{plain}
\bibliography{citations}
\end{document}